\documentclass{amsart}
\usepackage{amsmath}

\usepackage{amssymb}
\usepackage{amsthm}
\usepackage{amscd,amsbsy}
\usepackage{xcolor}
\usepackage[T1]{fontenc}
\usepackage{stmaryrd}
\usepackage{mathabx}
\usepackage{amsthm,amsmath,amssymb,amscd,graphics,enumerate,xspace,verbatim,url,stmaryrd,epic, eepic}
\usepackage{tikz-cd}
\usepackage{mathrsfs}
\usepackage{appendix}

\usepackage{hyperref}

\newtheorem{theorem}{Theorem}[section]
\newtheorem{lemma}[theorem]{Lemma}
\newtheorem{proposition}[theorem]{Proposition}
\newtheorem{corollary}[theorem]{Corollary}
\newtheorem{claim}[theorem]{Claim}

\theoremstyle{definition}
\newtheorem{definition}[theorem]{Definition}

\newtheorem{example}[theorem]{Example}

\newtheorem{definitions and remarks}[theorem]{Definitions and Remarks}

\theoremstyle{remark}

\newtheorem{remark}[theorem]{Remark}
\newtheorem{warning}[theorem]{Warning}

\numberwithin{equation}{section}

\newcommand{\exc}{\mathrm{exc}}

\newcommand{\rk}{\mathrm{rk}\,}
\newcommand{\Sing}{\mathrm{Sing}\,}
\newcommand{\Supp}{\mathrm{Supp}\,}

\newcommand{\ord}{\mathrm{ord}}

\newcommand{\lcm}{\mathrm{lcm}}

\newcommand{\cA}{{\mathcal A}}

\newcommand{\cC}{{\mathcal C}}
\newcommand{\cD}{{\mathcal D}}

\newcommand{\cF}{{\mathcal F}}
\newcommand{\cG}{{\mathcal G}}
\newcommand{\cH}{{\mathcal H}}

\newcommand{\cO}{{\mathcal O}}

\newcommand{\cR}{{\mathcal R}}

\newcommand{\Exc}{{\rm Exc} ~ }

\newcommand\pa{{\mathfrak a}}

\newcommand\pb{{\mathfrak b}}

\newcommand\pc{{\mathfrak c}}

\newcommand{\Fsing}{\mathcal{F}^{{\rm Sing}}}
\newcommand{\Freg}{\mathcal{F}^{{\rm Reg}}}

\newcommand{\RN}[1]{%
  \textup{\uppercase\expandafter{\romannumeral#1}}%
}

\def\sat{{\rm sat}}

\newcommand{\satpull}[1]{#1^*_{\sat}}

\newcommand{\calum}[1]{
\renewcommand{\thefootnote}{\bfseries\color{blue}
\arabic{footnote}}
\footnote{\bfseries\color{blue} {\textbf{Calum: } }#1}
\renewcommand{\thefootnote}{\arabic{footnote}}}

\begin{document}

\title[LCLF foliations]{On log canonical locally free foliations: local characterisation and relative resolution}
\author[A. Belotto da Silva]{Andr\'e Belotto da Silva}
\address{Universit\'e Paris Cit\'e and Sorbonne Universit\'e, UFR de Math\'ematiques, Institut de Math\'ematiques de Jussieu-Paris Rive Gauche, UMR7586,
F-75013 Paris, France.
Institut universitaire de France (IUF).}
\email{belotto@imj-prg.fr}
\author{Calum Spicer}
\address{Department of Mathematics, King’s College London, Strand, London WC2R 2LS, UK}
\email{calum.spicer@kcl.ac.uk}

\thanks{This research is supported by the Agence Nationale de la Recherche (ANR) projects ANR-25-ERCC-0003-01, ANR-22-CE40-0014 (Belotto da Silva) and partially supported by EPSRC (Spicer)}

\begin{abstract}
    We provide a characterisation of log canonical and locally free foliation singularities, generalising a well-known criterion due to McQuillan-Panazzolo.  We also establish some partial results on reduction of singularities of foliations to simple singularities and to log canonical and locally free foliation singularities. 
\end{abstract}

\maketitle

\setcounter{tocdepth}{1}
\tableofcontents

\section{Introduction}

The goal of this paper is to develop the study of several natural classes of foliation singularities in higher dimensions.  Our two main contributions here are the following.

\begin{enumerate}
    \item We provide a linear characterisation of log canonical and locally free (LCLF) foliations (cf. Definition \ref{def:lclf}) in any dimension, see Theorem \ref{th:CharacterizationSingular}.  This should be viewed as a higher rank analogue of the characterisation of log canonical vector fields due to McQuillan-Panazzolo, see \cite{McQP}.

    \item We show that LCLF foliations and co-rank $1$ simple foliations (cf. Definition \ref{def:simple}) are what we term \emph{dominant-thick classes} (we refer to Definition \ref{def:AlmostThick} for the definition of dominant-thick classes). Among other desirable properties, the pull-back of a foliation in any dominant-thick class of foliation singularities, $\mathcal C$, will always admit a functorial reduction of singularities to a foliation in $\mathcal C$, see Theorem \ref{thm:ResSubsClasses}.
\end{enumerate}

One of our main motivations here was to understand the problem of reduction of foliation singularities in higher dimensions.  One obstacle in this study is the lack of a clear picture of normal forms of singularities in higher dimensions, especially for foliations which are neither of rank one nor co-rank one.
Our characterisation of LCLF foliations should therefore be viewed as a first step toward a theory of normal forms in the intermediate rank situation.

Another guiding motivation was the problem of deciding whether a given foliation singularity is log canonical.  We refer to Definition \ref{def_lc} for the definition log canonical singularities, but we quickly recall the main ideas behind this class of singularities here.
Given a smooth variety, $X$, and foliation, $\mathcal F$, on $X$ we can associate to $\mathcal F$ a divisor on $X$, namely, the canonical class, $K_{\mathcal F}$.  For any divisor $E$ appearing on any birational model $\pi\colon \tilde X \to X$ we define the \emph{discrepancy} to be
\[a(E, \mathcal F):= ~ {\rm coefficient ~of } ~  E ~ {\rm in } ~ K_{\tilde{\mathcal F}} - \pi^*K_{\mathcal F}.\]
The discrepancy gives a measure of the singularities of $\mathcal F$ and the class of log canonical singularities is defined in terms of the discrepancies of the divisors appearing on any birational model of $X$.  Log canonical singularities are an indispensable class of singularities from the perspective of the global geometry of foliations, however,  without a resolution or reduction of singularities type statement it is typically infeasible to check whether or not a given foliation singularity is log canonical.  A key application of our characterisation is that it gives an effective method for checking log canonicity.  We refer to \cite{bongiorno2026} for some other interesting results in this direction.

\subsection{Local characterization of LCLF foliations}
We now explain our linear characterisation of LCLF foliations.

Let $X$ be a smooth variety, let $\mathcal F$ be a foliation on $X$ and let $\pa \in X$ be a point.
Let $\nabla \in T_{\mathcal F, \pa}$ be a vector field and suppose that $\nabla$ is singular at $\pa$.  In this case, $\nabla(\mathfrak m_{\pa}) \subset \mathfrak m_{\pa}$
where $\mathfrak m_{\pa}$ is the maximal ideal at $\pa$ and so $\nabla$
induces an endomorphism of the cotangent space
$T_X(\pa)^* = \mathfrak{m}_{\pa} / \mathfrak{m}_{\pa}^2$.

Suppose now that all vector fields $\nabla \in T_{\mathcal F, \pa}$ are singular at $\pa$, equivalently, $\dim_{\mathbb C} T_{\mathcal F}(\pa) = 0$.  We therefore have a mapping 
\[
\begin{matrix}
j^{1}_{\pa}: & T_{\cF, \pa} &\longrightarrow& \mathfrak{gl}(T_X(\pa)^*),\\
& \nabla & \mapsto & \overline{\nabla}
\end{matrix}
\]
and we consider the image of this mapping $\mathfrak{F}_{\pa} \subset \mathfrak{gl}(T_X(\pa)^*)$, which is clearly a complex sub-vector space. Moreover, since $\mathcal{F}$ is involutive, we conclude that $\mathfrak{F}_{\pa}$ is closed by Lie-brackets, and therefore is a Lie sub algebra of $\mathfrak{gl}(T_X(\pa)^*)$.

We are now ready to state our characterisation.

\begin{theorem}[Local characterisation of singular LCLF foliations]\label{th:CharacterizationSingular}
Let $(X, \mathcal F, E)$ be a complex foliated logarithmic manifold and suppose that $T_{\cF}$ is locally free. Let $\pa \in X$ be a point, and suppose that $\mbox{dim}_{\mathbb{C}}T_{\cF}(\pa) = 0$. The following are equivalent:
\begin{enumerate}
    \item The foliation $\cF$ is log canonical at $\pa$;
    \item The first order Lie algebra $\mathfrak{F}_{\pa} = j^1_{\pa}(\cF)$ satisfies
    \begin{itemize}
   \item  \(
\mbox{dim}_{\mathbb{C}}\, \mathfrak{F}_{\pa} = \mbox{rank}\, \cF_{\pa} 
\);
and 
\item every non-zero endomorphism $A \in  \mathfrak{F}_{\pa}$ is non-nilpotent. 
\end{itemize}
\end{enumerate}
Moreover, these conditions imply that $\mathfrak{F}_{\pa}$ is an abelian Lie algebra.
\end{theorem}

 The hypothesis that $\mbox{dim}_{\mathbb C}T_{\cF}(\pa) =0$ is not necessary, but to state the general case requires some additional stipulations on the presentation of $\mathcal F$ in terms of its local generators.  This can be done through the notion of a local splitting of the foliation, see 
 Definition \ref{def:Splitting}.  Roughly, we can decompose $\mathcal F$ into a regular and singular part
 $\mathcal F = \Freg \oplus \Fsing$ where $\dim_{\mathbb C}T_{\Fsing}(\pa) = 0$ such that $\mathcal F$ is log canonical if and only $\Fsing$ is log canonical.

This result was previously known for rank $1$ foliations, see \cite[Fact I.ii.4]{McQP}. Let us note that the proof in \cite{McQP} does not generalise, in a trivial way, to higher ranks.  The necessity of working with the splitting of $\mathcal F$ introduces several technical difficulties not present in the rank one case.  This is especially problematic when proving the implication $(2) \Rightarrow (1)$ and the method we adopt differs dominant-thickly from the approach taken in \cite{McQP} and instead relies on the methods of \cite{ABTW}.

One technical ingredient in the proof of this characterisation is a relative criterion of log canonicity for foliations, which we believe is of independent interest and utility.

\begin{theorem}[ = Theorem \ref{main_prop}]
Consider the following set up.

\begin{itemize}
\item Let $f\colon X \to Y$ be an equidimensional contraction between normal varieties.

\item Let $\mathcal F$ be a projectable foliation on $X$ and let $\mathcal G$ be its projection.

\item Let $\mathcal H$ be the foliation given by $T_{\mathcal H} = T_{X/Y} \cap T_{\mathcal F}$.
\end{itemize}

We make the following additional assumptions.

\begin{enumerate}
\item Suppose that $S(f, \mathcal F, \mathcal G) = 0$ (we refer to Proposition \ref{prop_canonical_comparison} for the definition of $S(f, \mathcal F, \mathcal G)$.

\item Let $\Sigma_Y \subset Y$ be a reduced divisor and let $\Sigma_X = f^{-1}(\Sigma_Y)$ considered as a reduced divisor.  Suppose that 
$f\colon X \setminus \Sigma_X\to  Y \setminus \Sigma_Y$ is unramified with respect to $\mathcal F$ and $\mathcal G$.

\item Suppose that $(\mathcal G, \Sigma_Y^{{\rm non-inv}})$ is log canonical.

\item Let $\Delta$ be a reduced divisor on $X$.  Suppose 
that $(\mathcal H, \Delta)$ is log canonical.
\end{enumerate}

Then $(\mathcal F, \Delta+\Sigma_X^{{\rm non-inv}})$ is log canonical.
\end{theorem}

We refer to Section \ref{s_relative} 
for the definitions of projectable foliation and the notion of ramification with respect to a projectable foliation.

\subsection{Dominant-thick classes of foliation singularities and relative resolution}

The importance of weighted blow ups in resolution problems is now well understood and we will not reiterate these considerations here, and refer to \cite{ABTW} for a longer discussion on this point.  We remark, however, that many classes of foliation singularities (including LCLF singularities, pre-simple and simple singularities) are only defined on manifolds.  It is a simple matter to extend these classes of singularities to foliated orbifolds by requiring the pull-back of the foliation to an orbifold chart falls into the corresponding class of foliated manifolds.  
We refer to Section \ref{ssec:OrbifoldsPreliminaries} for a brief presentation of the orbifold setting, and to \cite{ABTW} for generalities on foliated logarithmic manifolds and orbifolds. We set:

\begin{definition}
Let $\mathcal C$ be some class of foliated logarithmic manifolds (e.g. LCLF foliations, or co-rank $1$ simple foliations). We define the corresponding log-orbifold class $\mathcal C^{{\rm orb}}$, as the class of triples $(\underline X, \underline{\mathcal F}, \underline E)$ such that 
\begin{itemize}
    \item there exists an orbifold atlas $(U,\cF_{U},E_U) \to (\underline X, \underline{\mathcal F}, \underline E)$ satisfying $(U,\cF,E)$ is in $\mathcal C$; and 
\item the map $U \to \underline{X}$ is a finite Galois morphism with Galois group ramified only over components of $E$, that is, $\underline{X}\setminus \underline{E}$ is a manifold.
\end{itemize}
\end{definition}

This definition allow us to immediately discuss the classes of log canonical and locally free foliations, as well as simple co-rank $1$ foliations. Moreover, as explained above, our interest in dominant-thick classes comes from their importance in relative reduction statements.  We now present some of these reduction statements.

\subsubsection{(Orbifold) LCLF foliations}

\begin{theorem}[Relative LCLF resolution of singularities]
Consider a foliated logarithmic orbifold $(\underline X,\underline \cF,\underline E)$. Suppose that there exists a meromorphic (or rational) dominant morphism $\phi: (\underline X,\underline E)\dashrightarrow (\underline B,\underline E_{\underline B})$ whose graph projects properly over $\underline X$, and a foliation $\underline \cG$ over $\underline B$, such that $\underline \cF = \phi^{-1}\underline \cG$. Suppose, moreover, that one of the following hold true:
\begin{itemize}
\item Either $(\underline B, \underline \cG, \underline E_{\underline B} )$ is a log canonical and locally free foliated orbifold;

\item Or $\mbox{dim} \, \underline B \leq 3$.
\end{itemize}
Then, there exists a proper bimeromorphic (or  birational) morphism 
\[
\tau: (\underline X',\underline \cF',\underline E') \to (\underline X,\underline \cF,\underline E),
\]
where $\underline \cF'$ is the strict transform of $\underline \cF$, such that $(\underline X',\underline \cF',\underline E')$ is (an orbifold) log canonical and locally free foliation. The process is functorial for field extensions and smooth morphisms with respect to the pair $(\underline \cF,\phi)$.
\end{theorem}
This result follows from Theorems \ref{thm:ResSubsClasses} and \ref{thm_lclf_are_dominant-thick}, combined with \cite{McQP} and \cite{C}.

We remark that if $(\underline X', \underline{\mathcal F}', \underline E')$ is orbifold LCLF, then it is in general not the case that $T_{\underline{\mathcal F}'}$, considered as a subsheaf of the tangent sheaf of the singular variety $\underline X'$ (i.e., the coarse moduli of the corresponding orbifold), is locally free: the local freeness condition will only hold on the orbifold charts.  However, thanks to Lemma \ref{lem:LCLFOrbifold}, $\underline{\mathcal F}'$ will still be a log canonical foliation on the singular variety $\underline X'$.


\subsubsection{Pre-simple and simple singularities}

It is by now well understood that the classes of pre-simple and simple foliation singularities are of fundamental importance to the study of co-rank one foliations.
Roughly speaking, the class of simple singularities is the generalisation of the class of reduced singularities of vector fields on the plane to arbitrary dimension. 

Part of the interest in the class of pre-simple singularities is that they admit formal normal forms.

We show that pre-simple/simple singularities form a dominant-thick class, see Theorems \ref{thm:PreSimpleThick} and \ref{thm:SimpleThick} and as a consequence we have the following reduction statement.

\begin{theorem}[Pre-simple/simple reduction of co-rank $1$ foliations]\label{thm:ResSimple}
Consider a triple $(\underline X,\underline \cF,\underline E)$, where $\underline \cF$ is a co-rank $1$ foliation. Suppose that there exists a meromorphic (or rational) dominant morphism $\phi: (\underline X,\underline E)\dashrightarrow (\underline B,\underline E_{\underline B})$ whose graph projects properly over $\underline X$, and a co-rank $1$ foliation $\underline \cG$ over $\underline B$, such that $\underline \cF = \phi^{-1}\underline \cG$. Suppose, moreover, that one of the following hold true:
\begin{itemize}
\item Either $(\underline B, \underline \cG, \underline E_{\underline B} )$ is a simple (resp. pre-simple) foliated orbifold;
\item Or $\mbox{dim} \underline B \leq 3$.
\end{itemize}
Then, there exists a proper birational or bimeromorphic morphism $\tau: (\underline X',\underline \cF',\underline E') \to (\underline X,\underline \cF,\underline E)$ where $\underline \cF'$ is the strict transform of $\underline \cF$, such that $(\underline X',\underline \cF',\underline E')$ is simple (resp. pre-simple). The process is functorial for field extensions and smooth morphisms with respect to the pair $(\underline \cF,\phi)$.
%
\end{theorem}

This result follows from Theorems \ref{thm:ResSubsClasses} and \ref{thm:SimpleThick}, combined with \cite{C}.


\subsection{Methods}

Before discussing some of the techniques of our proofs, we would like to take some time to highlight some of the subtleties of working with foliation singularities, especially for the reader whose intuition is grounded in the theory of singularities of varieties.

One simple difference is that smoothness of a foliation is not preserved by blow ups. The reader familiar with most standard treatments of the singularities of the MMP will observe that it is therefore unclear if smooth foliations have canonical singularities.  This is true (cf. \cite{AD13}) but this property of smooth foliations is not an automatic consequence of the relevant definitions.
Similarly, it is even unclear if the blow up a log canonical and locally free foliation at a point remains log canonical.

Another seemingly innocuous issue is showing that 
\begin{align}
\label{bi_imp_intro}
    \text{$\mathcal F$ is log canonical} \Leftrightarrow \text{$\mathcal F \times \mathbb A^1$ is log canonical.}
\end{align}
For varieties this bi-implication is an easy consequence of resolution of singularities, however, for foliations we do not have access to an analogous resolution statement (except in low dimensions) and so the ``standard'' approach to proving such a result founders. 

In fact, showing that if $\mathcal F$ is log canonical, then $\mathcal F \times \mathbb A^1$ is log canonical forms a key step in our characterisation of LCLF foliation singularities.  We deduce this as a consequence of some more general statements regarding projectable foliations on fibre spaces, see Sections \ref{s_relative} and \ref{s_rel_crit_lc}, and our main result here is Theorem \ref{main_prop} which provides a rather general criterion for checking whether a foliation is log canonical.  We expect that these results will prove to be significant in several other applications, e.g., establishing canonical bundle type formulae for foliations, but we do not pursue this here.
We also provide proofs of several ``folklore'' results for foliation singularities, in particular, the fact that log canonicity of foliation singularities is an analytic (or formal) local property.  Again, for the reader whose expectations come from the singularity theory of varieties this is completely unsurprising- but as ever, the lack of a resolution statement is what necessitates more involved considerations when approaching this type of result for foliations.

\medskip

Let us now briefly sketch the proof of our characterisation of LCLF foliations.  
The first step is to use the notion of a splitting to reduce to the case where $X \cong \mathbb C^{n-k}\times \mathbb C^k$ and $\mathcal F$ is of the form $\mathcal G \times \mathbb C^k$ for a foliation $\mathcal G$ on $\mathbb C^{n-k}$ such that $\dim_{\mathbb C}T_{\mathcal G}(0) = 0$.  Note that \eqref{bi_imp_intro} shows that $\mathcal F$ is log canonical if and only if $\mathcal G$ is log canonical.  This sets up an induction on the rank of the singular part of the foliation, the case where the rank of $\mathcal G$ is equal to one being McQuillan-Panazzolo's characterisation.  To prove the implication $(2) \Rightarrow (1)$ we show that the existence of a vector field with nilpotent linear part in $T_{\mathcal G}$ implies the existence of a sequence of blow ups which either extracts a divisor of small log discrepancy, or which drops the rank of the singular part of the transform of $\mathcal G$ by one, allowing us to conclude by our induction hypothesis.

While the implication $(2) \Rightarrow (1)$ ultimately reduces to  McQuillan-Panazzolo's characterisation, the reverse implication requires a rather different approach.  Before explaining the approach taken here, let us recall some aspects of McQuillan-Panazzolo's elegant approach.  They observe that if a vector field $\partial$ admits a non-log canonical place $E$, then the filtration $F^\bullet\mathfrak m$ on the maximal ideal $\mathfrak m$ given by $\ord_E$ is not only preserved by repeated applications $\partial$, but is in fact shifted by one at each step, i.e., $\partial(F^i\mathfrak m) \subset F^{i+1}\mathfrak m$.  By a classical result of Chevalley, this shows that the induced action of $\partial$ on the Zariski co-tangent space is nilpotent.

In higher ranks this approach does not seem to work.  If $\mathcal F$ is generated by $\partial_1, \dots, \partial_r$ there is a priori no clear bound between the order of vanishing of $\partial_1\wedge \dots \wedge \partial_r$ along any divisor $E$ (which is what is detected by the log discrepancy) and the order of vanishing $\partial_i$ along $E$, and therefore, there is no obvious filtration on $\mathfrak m$ which is compatible with the action of each $\partial_i$ in a way which can be easily exploited.

Instead, we show directly that foliations which satisfy the conditions proposed in (2) are stable under blow ups in $\mathcal F$-aligned centres.  It follows from \cite{ABTW} that any valuation can be reached by a sequence of blow ups in $\mathcal F$-aligned centres.  Combining these two observations allows us to conclude by a simple induction.  Let us remark that as a corollary of this argument we see that in fact log canonical and locally free foliation singularities are preserved by blow ups in $\mathcal F$-aligned centres, and in particular are preserved by point blow ups.

\medskip

Our final results relate to relative reduction statements, and the key ingredient here is the notion of a dominant-thick class of foliation singularities and a very general relative reduction statement, Theorem \ref{thm:ResSubsClasses}.

Showing that (orbifold) LCLF foliations form a dominant-thick class
follows quite directly from the proof of our main characterisation, so let us explain some of the ideas in showing that pre-simple and simple singularities form a dominant-thick class.
For pre-simple singularities the key idea is to connect the class of pre-simple singularities to the class of log smooth foliations. 
We recall that a foliated logarithmic manifold $(X, \mathcal F, E)$ is said to be log smooth if $T_{\mathcal F} \subset T_X(-\log E)$ is a sub-bundle.
We show that up to adding a (formal) divisor to our boundary, every pre-simple singularity is log smooth, and conversely, every log smooth foliation singularity is pre-simple.  
By \cite{ABTW} the class of log smooth singularities is dominant-thick and we can therefore conclude.

The class of simple singularities, however, does not admit a straightforward reinterpretation in terms of other known classes of singularities.  Indeed, the definition of simple singularities is quite subtle and is defined explicitly in terms of certain formal normal forms.  This presents some serious technical difficulties: indeed, the definition of an $\mathcal F$-aligned centre involves a particular choice of coordinates, and the definition of the formal normal forms defining a simple singularity also involves a particular choice of (formal) coordinates.  A priori, these are different coordinate systems and relating these coordinate systems seems to be a delicate issue.

We adopt a different perspective on simple singularities: namely, they are the pre-simple singularities which are non-dicritical and admit set of (formal) separatrices which are modelled on $\{x_1\cdots x_\tau = 0\} \subset \mathbb C^n$ where $\tau$ is the dimension type of the simple singularity.  These qualitative properties of simple singularities can be easily shown to persist under $\mathcal F$-aligned blow ups, allowing us to conclude.

\subsection*{Acknowledgements and AI Declaration}
We thank Dan Abramovich, Michael Temkin and Federico Bongiorno for many helpful discussions, and Dominique Cerveau for an interesting discussion about the example in Section \ref{ssec:ExSemi-SimpleSl2}. Finally, we thank Stéphane Druel, Jorge Vit\'{o}rio Pereira, Paolo Cascini, Priyankur Chaudhuri and Roktim Mascharak for raising questions about simple and log canonical foliations that motivated the present project. 

The first author made limited use of ChatGPT Plus for language editing and minor expositional improvements. All mathematical results and arguments in the present paper were developed independently of AI.

\section{Preliminaries and notation}
By variety we mean a reduced complex analytic space.  If our complex analytic space is a quasi-projective variety, then we will call it a complex algebraic variety.

\subsection{(Logarithmic) foliations}
By a {\bf foliation} $\mathcal F$ on a normal variety $X$ we mean the data of a saturated coherent subsheaf $T_{\mathcal F}\subset T_X$ which is closed under Lie brackets.  We refer to $T_{\mathcal F}$ as the tangent sheaf of the foliation.
If $T_{\mathcal F}
\subset T_X$ is only assumed to be closed under Lie brackets then we refer to $\mathcal F$ as an involutive distribution.

Given a logarithmic manifold $(X, E)$, i.e. a pair of a smooth variety $X$ and a simple normal crossings divisor $E \subset X$, by a {\bf logarithmic foliation} $\mathcal F^{\rm log}$ we mean the data of a saturated coherent subsheaf $T_{\mathcal F^{\rm log}} \subset T_X(-\log E)$ which is closed under Lie brackets.
When it is clear from context that we are working on a logarithmic manifold, we will assume that all our foliations are logarithmic foliations and will therefore drop the superscript ${\rm log}$.

Let $X$ be a smooth variety, let $\mathcal F$ be a foliation on $X$, let $\pa \in X$
be a point, and let $\kappa(\pa)$ be its residue field.
We have a natural morphism of $\kappa(\pa)$-vector spaces $T_{\mathcal F}\otimes \kappa(\pa) \to T_X \otimes \kappa(\pa)$ and we denote by $T_{\mathcal F}(\pa)$ the image of this morphism.
Thus, if $T_{\mathcal F}$ is locally free we have that $\dim_{\kappa(\pa)}  T_{\mathcal F}(\pa) = \rk \mathcal F$
precisely when $\mathcal F$ is non-singular at $\pa$.

Let $X$ be a normal variety and let $\partial_1, \dots, \partial_r$ be vector fields on $X$.  We will denote the distribution generated by $\partial_1, \dots, \partial_r$ by $\langle \partial_1, \dots, \partial_r\rangle$.

Let $\mathcal F$ be a foliation on $X$.  We denote by $N^*_{\mathcal F} \subset \Omega^1_X$ the annihilator of $T_{\mathcal F}$, i.e., 
\[
N^*_{\mathcal F}(U) = \{ \omega \in \Omega^1_U : v(\omega) = 0,  \forall v\in T_{\mathcal F}(U)\}.
\]

Let $\mathcal F$ be a foliation on a normal variety $X$. Given an irreducible divisor $D \subset X$
we set 
\[
\epsilon(\mathcal F, D) :=
\begin{cases} 0 ~ \text{if $D$ is $\mathcal F$-invariant} \\ 1 \text{ if $D$ is not $\mathcal F$-invariant.}
\end{cases}
\]
If $\mathcal F$ is clear from context we will write $\epsilon(D)$ instead of $\epsilon(\mathcal F, D)$.  Given an $\mathbb R$-Weil divisor 
$R = \sum a_iR_i$ on
$X$ where $R_i$ is irreducible we set the non-invariant part to be $R^{\rm non-inv} = \sum a_i\epsilon(\mathcal F, R_i)R_i$ and 
$R^{\rm inv} = R-R^{{\rm non-inv}}$.

Let $(X, E)$ be a logarithmic manifold and let $\mathcal F^{{\rm log}}$ be a logarithmic foliation.  There is a unique foliation $\mathcal F$ we can associate to $\mathcal F^{\rm log}$, namely, the one given by the saturation of $T_{\mathcal F^{\rm log}}$ in $T_X$.   Note that the canonical divisors are related by 
\[K_{\mathcal F^{\rm log}} = K_{\mathcal F}+E^{{\rm non-inv}}\]
where the non-invariant part of $E$ is considered with respect to $\mathcal F$.
\medskip

\subsection{Transform of an integrable distribution under generically \'etale morphisms}

  Let $X$ be normal variety and let $\mathcal F$ be foliation on $X$.  
Given a dominant morphism $p\colon X' \to X$ we define the {\bf transform of $\mathcal F$}, denoted $p^{-1}\mathcal F$, to be saturation in $T_{X'}$
of the pre-image of $T_{\mathcal F}$ under the map ${\rm d}p\colon T_{X'} \to p^*T_X$.  Note that the co-rank of $\mathcal F$ is equal 
to the co-rank of $p^{-1}\mathcal F$ and that a general fibre of $p$ will be tangent to $p^{-1}\mathcal F$.

Now, let $(X, E)$ be a logarithmic manifold, let $\mathcal F^{\rm log}$ be a logarithmic foliation on $(X, E)$ and let $p\colon (X', E') \to (X,  E)$ be a dominant morphism between logarithmic manifolds (i.e., $p^{-1}(E) \subset E'$).
We define the {\bf strict transform of $\mathcal F^{\log}$}, denoted $p^s\mathcal F^{\rm log}$, to be saturation in $T_{X'}(-\log E')$ of the pre-image of 
$T_{\mathcal F^{\rm log}}$ under the map 
${\rm d}p\colon T_{X'}(-\log E) \to T_X(\log E)$.

If we are working only with logarithmic varieties and logarithmic foliations then by slight abuse of notation we will denote the strict transform of $\mathcal F^{\rm log}$ by $p^{-1}\mathcal F$.

\subsection{Orbifolds and singular foliations}\label{ssec:OrbifoldsPreliminaries}  As illustrated by the example of Sánchez-Sanz \cite[Section 1.4]{Pan}, weighted blow-ups are  necessary for the resolution of singular foliations. Since these blow-ups introduce quotient singularities, we are naturally led to work with \emph{orbifolds}.

Recall that a complex analytic space $\underline{X}$ is a {\bf smooth orbifold} if it is locally isomorphic to a quotient $U/G$, where $U\subset\mathbb{C}^n$ is a neighbourhood of the origin and $G\subset\mathrm{GL}_n(\mathbb{C})$ is a finite group acting on $U$. We denote such a chart by $(U,G,\varphi)$, where $\varphi:U\to\underline{U}\subset\underline{X}$ is the quotient map. We may assume that $G$ contains no pseudoreflections. In the algebraic setting, the analogous constructions require étale-local charts and are more naturally formulated in terms of smooth Deligne–Mumford stacks. Although our results also hold in this setting, we restrict most of the exposition to the analytic category for simplicity, and we add comments about the algebraic category when necessary, c.f. \cite{ABTW}.

By a {\bf logarithmic orbifold}, we mean a pair $(\underline{X},\underline{E})$, where $\underline{X}$ is a smooth orbifold and $\underline{E}$ is a reduced divisor with simple normal crossings in orbifold charts. More precisely, for every chart $(U,G,\varphi)$, the divisor $E=\varphi^{-1}(\underline{E})$ is a $G$-invariant simple normal crossings divisor on $U$. By a {\bf foliation} $\underline{\cF}$ on a smooth orbifold $\underline{X}$ we mean the data of a saturated coherent subsheaf $T_{\underline{\cF}}\subset T_{\underline{X}}$ which is closed under Lie brackets. If $T_{\underline{\cF}} \subset T_{\underline{X}}$ is only assumed to be closed under Lie brackets then we refer to $\underline{\cF}$ as an involutive distribution. By a {\bf logarithmic foliation} $\underline{\cF}^{\rm log}$ we mean the data of a saturated coherent subsheaf $T_{\underline{\cF}^{\rm log}} \subset T_{\underline{X}}(-\log \underline{E})$ which is closed under Lie brackets. In each orbifold chart, these correspond to the sheaves of $G$-invariant derivations in $\cD_U$ and $\cD_U(-\log E)$, respectively. Finally, a {\bf foliated logarithmic orbifold} is the given of a triple $(\underline{X},\underline{\cF}^{\log},\underline{E})$.

Divisors play a central role throughout birational geometry, and it is therefore natural to incorporate them into our framework from the start. Their roles in resolution of singularities and in the minimal model program, however, do not always coincide. For foliations, this distinction is particularly relevant because of \emph{dicritical} components, that is, irreducible components of $\underline E$ along which the logarithmic foliation $\underline{\cF}^{\log}$ differs from $\underline{\cF}$. We discuss this distinction further in Section \ref{ssec:RemarkLog}. Throughout most of the paper, we adopt the logarithmic viewpoint, with the exception of Section \ref{sec:LCLF}, where considerations arising from the minimal model program take precedence.

\subsection{Weighted blow-up and Weighted decomposition}
\label{s_wbu}
We recall the general setting for weighted blow-ups as presented it \cite{ABTW}. Let $(X, E)$ be a logarithmic orbifold.  An $E$-adapted weighted centre is a coherent sheaf of rational Rees algebras $\cR$ which at every point $\pa\in X$ admits a presentation:
\[
\cR_{\pa} = \cR \cdot \cO_{X,\pa} = \cO_{X,\pa}[x_1 t^{1/a_1},\ldots,x_rt^{1/a_r}]^{{\rm int}}
\]
where $x_1,\ldots,x_r \in \cO_{X,\pa}$ coordinates in an orbifold chart may be completed into a coordinate system  $(x,y) = (x_1,\ldots,x_r,y_1,\ldots,y_{n-r})$ of $\cO_{X,\pa}$ such that
\begin{itemize}
    \item $E$ is locally a union of coordinate hyperplanes in respect to this coordinate system; and 
    \item $a_1,\ldots,a_r \in \mathbb{N}_{>0}$ are such that $\gcd (a_1,\ldots,a_r) = 1$.
\end{itemize}  Note that this rational Rees algebra is related to the standard Rees algebra:
\[
\cO_{X,\pa}[x_1 s^{w_1},\ldots,x_rs^{w_r}]^{{\rm int}}
\]
where we take $N = \lcm (a_1,\ldots,a_r)$, $w_i= N/a_i$ and $s = t^{1/N}$. 

In particular, denote by $R:=\mathbb C\{x,y\} \cong \cO_{X,\pa}$ the local ring, together with a fixed system of local coordinates. We consider the weight vector
\[
w = (w_1,\ldots,w_r) \in \mathbb{N}^r.
\]
The weighed centre induces a monomial semi-valuation $\nu_w: R \to \mathbb{Z}\cup \{ \infty \}$, where:
\[
\nu_w(x_i)=w_i,
\qquad
\nu_w(y_j)=0.
\]
Now, $R$ is naturally regarded as the completion of the graded $\mathbb C \{y\}$-algebra:
\[
R = \overline{\bigoplus_{m\in \mathbb{N}} R_m}, \quad \text{ where } \quad  R_m = \bigoplus_{< w,\beta>=m} \mathbb C \{y\}\,x^\beta
\]
and, every element $f\in R$ admits a unique expansion
\[
f=\sum_{m\ge0} f_m,
\qquad
f_m\in R_m,
\]
into $w$-homogeneous components.

The weighted decomposition of $R$ induces a corresponding decomposition of derivations into $w$-homogeneous components. Namely, a derivation
$\partial_k$ is said to have $w$-degree $k$ if
\[
\partial_k(R_m)\subseteq R_{m+k}
\]
for every $m\geq 0$, where $R_m=0$ if $m<0$. Similarly, every derivation
$\partial$ admits a unique expansion
\[
\partial=\sum_{k\in\mathbb Z}\partial_k,
\]
where each $\partial_k$ is $w$-homogeneous of degree $k$.  Note that $\partial_{x_i}$ has negative weight $-w_i$.
We say that $\partial$ is $w$-non-negative if $\partial_k=0$ for all $k<0$. 
Note that the Rees algebra $\cR_{\pa}$ is invariant by a derivation $\partial$ if, and only if, $\partial$ is $w$-non-negative (note that here we extend the derivation $\partial$ to $\cO_X[t]$ by setting $\partial(t) = 0$).

\subsection{Definition of log canonical singularities}

\begin{definition} 
\label{def_lc}
Let $\mathcal F$ be a foliation on a normal variety (resp. normal algebraic variety) $X$, let $\Delta \ge 0$ be a $\mathbb Q$-divisor such that $K_{\mathcal F}+\Delta$ is $\mathbb Q$-Cartier and let $\varphi\colon Y\to X$ be a bimeromorphic (resp. birational) morphism. 
Then we may write
$$
K_{\mathcal F_Y}+\Delta_Y=\varphi^*(K_{\mathcal F}+\Delta) + \sum_E a(E,\mathcal F, \Delta)E
$$
where the sum runs over all the exceptional divisors $E$ of $\varphi$, $\mathcal F_Y$ is the foliation induced on $Y$ and $\Delta_Y = \varphi_*^{-1}\Delta$, the strict transform of $\Delta$. 
Then the rational number $a(E,\mathcal F, \Delta)$
is called the {\bf discrepancy} of $(\mathcal F, \Delta)$ with respect to $E$.  When $\Delta = 0$ we will denote $a(E, \mathcal F, 0) = a(E, \mathcal F)$. Note that it only depends on the valuation associated to $E$ and not to the choice of bimeromorphic morphism $\varphi \colon Y\to X$. We define the {\bf log discrepancy} to be $A(E, \mathcal F, \Delta) = a(E, \mathcal F, \Delta)+\epsilon(E)$.

We say that  $(\mathcal F, \Delta)$ is log canonical if for all divisors $E$ above $X$ we have
\[a(E,\mathcal F, \Delta)\ge -\epsilon(E) ~ \text{equivalently, } A(E, \mathcal F, \Delta) \ge 0.\]
\end{definition}

\subsection{A remark on logarithmic foliations vs log pairs.}\label{ssec:RemarkLog}
Let us now take a moment to briefly explain the log discrepancy in terms of logarithmic foliations on logarithmic manifolds.

Let $(X, B)$ be a logarithmic manifold and let $\mathcal F^{\log}$ be a logarithmic foliation.  Let $p\colon (Y, C) \to (X, B)$ be a birational modification where $C = p_*^{-1}B+\Exc p$.  
Let $\mathcal G^{\log} = p^s\mathcal F$, the strict transform of $\mathcal F^{\log}$.

Then we may write 
\[K_{\mathcal G^{\log}} = p^*K_{\mathcal F^{\log}}+\sum_{E \subset \Exc p} A_EE.\]
We say that logarithmic foliation $\mathcal F^{\log}$ is log canonical if $A_E \ge 0$ for all divisors $E$ above $X$.

Let $\mathcal F$ be the foliation associated to $\mathcal F^{\log}$
and let $\mathcal G$ be the foliation associated to $\mathcal G^{\log}$. Clearly, $\mathcal G = p^{-1}\mathcal F$ and as noted earlier we have equalities
\[K_{\mathcal F^{\log}} = K_{\mathcal F}+B^{{\rm non-inv}}\]
and \[K_{\mathcal G^{\log}} = K_{\mathcal G}+C^{{\rm non-inv}} = K_{p^{-1}\mathcal F}+p_*^{-1}B^{{\rm non-inv}}+\sum_{E \subset \Exc p}\varepsilon(E)E.\]
This implies that 
\[A_E = A(E, \mathcal F, B^{{\rm non-inv}})\]
and therefore the logarithmic foliation $\mathcal F^{\rm log}$ is log canonical if and only if the associated foliated pair $(\mathcal F, B^{{\rm non-inv}})$ is log canonical.

It follows that for pairs $(\mathcal F, B)$ where $\mathcal F$ is a foliation and $B$ is a reduced non-$\mathcal F$-invariant divisor, the notions of logarithmic foliation and foliated pair are essentially equivalent.  For different applications, however, it is important to allow boundaries with arbitrary $\mathbb R$-coefficients.  Moreover, for some of the calculations we do below it is convenient to allow boundaries with negative coefficients and invariant components.  Because of these broader applications and this additional technical flexibility we have opted to phrase the results of this section using the terminology of foliation pairs, rather than using the terminology of logarithmic foliations, although it is straightforward to translate our results into formalism of logarithmic foliations.

To make our differing uses of logarithmic foliations and foliation pair clear, we will use Greek letters $\Delta, \Sigma, \dots$ to represent the boundaries in a foliation pair $(\mathcal F, \Delta)$, and when working with logarithmic foliations we will always use Roman letters $D, E, \dots$ to denote the relevant boundary.

\subsection{Log canonicity and covers}
The following lemma records some basic properties of log canonical singularities and their relation to finite covers.

\begin{lemma}
\label{lem_RH}
    Let $\sigma\colon X' \to X$ be a finite morphism between normal varieties, let $\mathcal F$ be a foliation on $X$, let $\mathcal F' = \sigma^{-1}\mathcal F$ and let $\Delta, \Delta'$ be $\mathbb Q$-divisors (not necessarily effective) such that 
    \[K_{\mathcal F'}+\Delta' = \sigma^*(K_{\mathcal F}+\Delta).\]
    Then, 
    \begin{enumerate}
        \item $(\mathcal F', \Delta')$ is log canonical if and only if $(\mathcal F, \Delta)$ is log canonical;
        \item if $X = X'/G$ where $X'$ is $\mathbb Q$-factorial, $G$ is a finite group, $\mathcal F = \mathcal F'/G$ and $\mathcal F'$ is log canonical, then $\mathcal F$ is log canonical;
        \item if $\mathcal F$ is log canonical and the branch divisor of $\sigma$ is $\mathcal F$ invariant (equivalently, the ramification divisor is $\mathcal F'$ invariant), then $\mathcal F'$ is log canonical
    \end{enumerate}
\end{lemma}
\begin{proof}
    To prove (1) we observe that the proof of \cite[Proposition 5.20]{KM98} adapts equally well to the foliated setting, making use of the foliated Riemann-Hurwitz formula, cf. \cite[Proposition 2.9]{CSsurvey}.

    To prove (2) let $\sigma\colon X' \to X'/G = X$ be the quotient morphism and note that we may write by the foliated Riemann-Hurwitz formula $K_{\mathcal F'} - R = \sigma^*K_{\mathcal F}$ where $R \ge 0$.  Since $\mathcal F'$ is log canonical, it follows immediately that $(\mathcal F', -R)$ is log canonical and hence $\mathcal F$ is log canonical by (1).

    (3) follows by observing, again by foliated Riemann-Hurwitz, that $K_{\mathcal F'} = \sigma^*K_{\mathcal F}$ and we may again conclude by (1).
\end{proof}

\subsection{Some folklore: analytic vs. algebraic}
A priori, the definition of log canonicity depends on the topology we are working in, i.e., it depends on the kind of centres which we are allowed to blow up.
In particular, it is not clear from the definition that if a foliation $\mathcal F$ on a normal algebraic variety $X$ is log canonical, then its analytification $\mathcal F^{\rm an}$ on $X^{\rm an}$ is again log canonical.  Similarly, it is not clear that log canonicity is a Euclidean local property, i.e., if $U \subset X$ is a Euclidean open set, not every bimeromorphic modification of $U$ extends to $X$ so again it is a priori unclear that if $\mathcal F$ is log canonical, then $\mathcal F|_U$ is log canonical.

In the case of varieties, all these notions are easily seen to coincide as a consequence of resolution of singularities.  For foliations, the equivalence of these notions is perhaps less clear, although certainly known to experts. Since this equivalence plays a central role in later arguments, we present a proof of this equivalence.

\begin{proposition}
\label{prop:algebraictoanalytic}
Let $X$ be a normal variety, let $\mathcal F$ be a foliation on $X$ and let $\Delta \ge 0$ be a $\mathbb Q$-divisor.
Let $\pa \in X$ be a closed point and let $\pa \in U\subset X$ be Euclidean neighbourhood of $\pa$. 
\begin{enumerate}
\item Suppose that $(\mathcal F, \Delta)$ is log canonical.  Then $(\mathcal F|_U, \Delta|_U)$
is log canonical.
\item Suppose that $(\mathcal F, \Delta)$ is log canonical.  Then $(\widehat{\mathcal F}, \widehat{\Delta})$ is log canonical 
where $(\widehat{\mathcal F}, \widehat{\Delta})$ is the restricted pair on $\hat{X}$, the formal completion of $X$ at $\pa$.
\item Suppose that $X$ is an algebraic variety and that $(\mathcal F, \Delta)$ is log canonical with respect to blow ups in algebraic centres.  Then $(\mathcal F|_U, \Delta|_U)$
is log canonical.
\end{enumerate}
\end{proposition}
\begin{proof}
We first consider (2). Let us suppose that $(\widehat{\mathcal F}, \widehat \Delta)$ is not log canonical and we will aim to show that $(\mathcal F, \Delta)$ is not log canonical.
We first show that there exists a divisorial valuation $E$ over $X$ such that $a(E, \widehat{\mathcal F}, \widehat \Delta)<-\epsilon(E)$ and $c_X(E) = \pa$.

By assumption there exists a birational modification $\pi\colon \widehat X'\to \widehat X$ and a $\pi$-exceptional divisor $F$ such that $a(F, \mathcal{\widehat F}, \widehat \Delta) <-\epsilon(F)$ and 
$x \in c_{\widehat X}(F)$.
Perhaps passing to a higher model we may assume moreover that $(\widehat X', \exc ~ \pi+\Supp \pi_*^{-1}\Delta)$ is log smooth and $\pi^{-1}(\pa)$ is pure codimension one.  Let $F'$ be an irreducible component of $\pi^{-1}(\pa)$ such that $F \cap F' \neq \emptyset$ and let $\Sigma := F \cap F'$.

For ease of notation set \[a = a(F, \widehat {\mathcal F}, \widehat{\Delta}),  a' = a(F', \widehat{\mathcal F}, \widehat \Delta), c =a-\epsilon(F) ~\text{and}~ c' =a'-\epsilon(F').\]
In a neighbourhood of $\Sigma$ we have that $\pi^*(K_{\widehat{\mathcal F}}+\widehat{\Delta}) = K_{\widehat{\mathcal F'}}+aF+a'F'$
and hence for any divisor $E$ over $\widehat X$ we have
\begin{align}
\label{discrep_eq_1}
A(E, \widehat{\mathcal F}, \widehat{\Delta}) = A(E, \widehat{\mathcal F}', aF+a'F')
\end{align}

From (\ref{discrep_eq_1}) and Lemma \ref{lem_discrep_ineq} we see that 
\begin{align*}
A(E, \widehat{\mathcal F}, \widehat{\Delta}) &= A(E, \widehat{\mathcal F}', aF+a'F') \\
&= A(E, \widehat{\mathcal F}, \epsilon(F)F+\epsilon(F')F')+
\ord_E(cF+c'F') \\
&\le A(E, \widehat{X}', F+F')+\ord_E(cF+c'F'))\\
&= 
A(E, \widehat{X}', (1+c)F+(1+c')F').
\end{align*}

By assumption $c>0$, hence the pair $(\widehat{X}', (1+c)F+(1+c')F')$ is not log canonical.  In fact, 
by the proof of \cite[Corollary 2.31]{KM98}, it follows that for any $d \in (-\infty, -1)$ there exists a sequence of blow ups $p\colon \tilde U \to \widehat X'$ which are toroidal with respect to $(\widehat X', F+F')$ and which extract
a divisor $E$ with log discrepancy $A(E, \widehat X', (1+c)F+(1+c')F')< d$.   
Indeed, choosing local coordinates $(x_1, x_2, \dots, x_n)$ about a general point of $\Sigma$ such that $F = \{x_1 = 0\}$ and $F' = \{x_2 = 0\}$ we see that
the weighted blow up in $\{x_1 = x_2 = 0\}$ where the weight of $x_1$ is $=w_1$ and weight of $x_2$ is $=1$ extracts a divisor $E$ such that 
\[a(E, \widehat X, F+F') = -1 \text{ and } \ord_E (cF+c'F') = w_1c+c'\]
and hence \[a(E, \widehat{X}', (1+c)F+(1+c')F') = -1-w_1c-c'.\]
Since $c>0$, by taking $w_1 \gg 0$ we can make the discrepancy $a(E, \widehat X', (1+c)F+(1+c')F')$ (and hence the log discrepancy) arbitrarily negative, as claimed.
By construction the centre of $E$ on $X$ is exactly $x \in X$ and so we have constructed our desired valuation.

We now show that $E$ can be extracted by a sequence of blow ups in subvarieties of $X$, and in the case that $X$ is algebraic, by a sequence of algebraic subvarieties of $X$.
Without loss of generality we may freely replace $X$ by a resolution of singularities, so we may assume that $X$ is smooth.
We now construct a sequence of blow ups of $X$  as follows.  Let $X_0 := X$, let $Z_0 := \pa = c_{X_0}(E)$ and let $\alpha_1\colon X_1 \to X_0$ be the blow up in $Z_0$.
Assume that $X_i$ has been defined.  We set $Z_i := c_{X_i}(E)$ and let $\alpha_{i+1}\colon X_{i+1} \to X_i$ be the blow up in $Z_i$.  
Note that $Z_i \subset p_i^{-1}(x)$ where $p_i\colon X_i \to X$ is the obvious birational morphism and so in fact $Z_i \subset X_i$ is an analytic subvariety, and in the the case that $X_i$ is algebraic then $Z_i$ is an algebraic subvariety and in particular, if $X$ is algebraic this shows that $X_{i+1} \to X_i$ is a birational modification (not just bimeromorphic).  By 
\cite[Theorem VI.1.3]{kollarrational} 
this sequence of blow ups will eventually extract $E$ which in turn shows that $(\mathcal F, \Delta)$ is not log canonical.  
Claims (2) and (3) follow easily.  Claim (1) follows from a similar argument.
\end{proof}

The following lemma was used in the proof of Proposition \ref{prop:algebraictoanalytic}.

\begin{lemma}
\label{lem_discrep_ineq}
Let $X$ be a smooth variety, let $\Delta \subset X$ be a reduced simple normal crossings divisor and
let $\mathcal F$ be a foliation of rank $=r$ on $X$. Then, for any divisor $E$ over $X$ we have 
\[A(E, \mathcal F, \Delta_{{\rm non-inv}}) \le A(E, X, \Delta).\]
\end{lemma}
\begin{proof}
Away from $\Sing \mathcal F$ we have the following exact sequence 
\[0 \rightarrow N^*_{\mathcal F} \to \Omega^1_X \rightarrow (T_{\mathcal F})^* \to 0\] which naturally gives 
exact sequence \[0 \rightarrow N^*_{\mathcal F}(\log \Delta) \to \Omega^1_X(\log \Delta) \to (T_{\mathcal F}(-\log \Delta))^* \to 0.\] 
Note that $\det \Omega^1_X(\log \Delta) \cong \mathcal O(K_{X}+\Delta)$
and $\det (T_{\mathcal F}(-\log \Delta))^* = \mathcal O(K_{\mathcal F}+\Delta_{{\rm non-inv}})$ and set $\det N^*_{\mathcal F}(\log \Delta) = \mathcal O(N)$ so that we have 
\[
K_{X}+\Delta = K_{\mathcal F}+\Delta_{{\rm non-inv}} +N.
\]

Let $p\colon X' \to X$ be a modification which extracts $E$, let $\Delta' = p_*^{-1}\Delta+\exc \, p$ and let $\mathcal F' = p^{-1}\mathcal F$.  We have a morphism $p^*\Omega^1_X(\log \Delta) \to \Omega^1_{X'}(\log \Delta')$ and let $\mathcal M$ be the saturation of the image of $p^*N^*_{\mathcal F}(\log \Delta)$ under this morphism so that (away from $\Sing \mathcal F'$) 
we have an exact sequence 
\[0 \to \mathcal M \to \Omega^1_{X'}(\log \Delta') \to  (T_{\mathcal F'}(-\log \Delta'))^* \to 0\]
and hence we have equalities $K_{X'}+D' = K_{\mathcal F'}+\Delta'_{{\rm non-inv}}+M$ where $\det \mathcal M = \mathcal O(M)$.
Notice that $B: = M - p^*N \ge 0$ and is $p$-exceptional, 
hence \[K_{X'}+\Delta' -p^*(K_X+\Delta) = (K_{\mathcal F'}+\Delta'_{{\rm non-inv}}) - p^*(K_{\mathcal F}+\Delta_{{\rm non-inv}})+B\]
and our claim follows.
\end{proof}

\begin{remark}
    \label{rem_arb_neg}
We record here a consequence of the proof of Proposition \ref{prop:algebraictoanalytic}.  If $X$ is  a normal variety, $\mathcal F$ is a foliation on $X$ and $\Delta$ is a divisor such that $K_{\mathcal F}+\Delta$ is $\mathbb Q$-Cartier and $(\mathcal F, \Delta)$ is not log canonical, then there exists a closed point $\pa \in X$ such that for any $c \in \mathbb R$ there exists a divisor $E$ centred over $\pa$ such that $a(E, \mathcal F, \Delta)<c$.  
The corresponding statement for varieties, of course, is well-known.
\end{remark}

\section{The relative canonical divisor of a projectable foliation}
\label{s_relative}

In this section we consider some general formulae which, given an equidimensional contraction $f\colon X \to Y$ and a foliation $\mathcal F$ (resp. $\mathcal G$) on $X$ (resp. $Y$) such that $df(T_{\mathcal F}) = T_{\mathcal G}$, compute the ``relative canonical divisor'' between $\mathcal F$ and $\mathcal G$, namely, $K_{\mathcal F/\mathcal G} := K_{\mathcal F}-f^*K_{\mathcal G}$.  These calculations will play an important role in our log canonicity criteria for foliations, but we also expect them to be of independent interest and use.

We start by recalling the notion of the \emph{ramification divisor} of $f$ with respect to $\cF$.  We will later  introduce the notion of \emph{deviation} in Proposition \ref{prop_canonical_comparison} which is in some sense a ``correction'' term for the ramification.

Let $f\colon X \to Y$ be a contraction between normal varieties, that is, a projective morphism with such that $f_{\ast}\cO_X = \cO_Y$.
The following definition is due to Druel, cf. \cite[\S 2.7]{MR3743107}.  The presentation here is slightly different than Druel's, but is equivalent to the notion given in \cite{MR3743107}.

\begin{definition}[ Projectable foliation]
Let $\mathcal G$ be a foliation on $Y$ and let $\mathcal F$ be a foliation on $X$ such that the morphism 
${\rm d}f\colon T_{\mathcal F} \to f^*T_Y$ factors through $f^*T_{\mathcal G} \to f^*T_Y$ (equivalently $\mathcal F \subset f^{-1}\mathcal G$)
and ${\rm d}f\colon T_{\mathcal F} \to f^*T_\mathcal G$  is generically surjective.
Following \cite[\S 2.7]{MR3743107} we say that $\mathcal F$ is projectable along $f$ and that $\mathcal G$ is the projection along $f$.      
\end{definition}

\begin{definition}[Ramification divisor for equidimensional contractions]
Let $f\colon X \to Y$ be an equidimensional contraction between normal varieties.
We define the {\bf ramification divisor of $f$} to be \[R(f) := \sum_{D \subset Y} f^*D - (f^*D)_{{\rm red}}\] where the sum is over all prime 
divisors in $Y$.  Note that even though $D$ is not necessarily $\mathbb Q$-Cartier, since $f$ is 
equidimensional the pull-back is still well defined.

If $R(f)= 0$ we say that $f$ is {\bf unramified}.
\end{definition}

We now extend the notion of ramification divisor to projectable foliations.

\begin{definition}
   [Ramification divisor for projectable foliations] 
   Let $f\colon X \to Y$ be an equidimensional contraction between normal varieties, let $\mathcal F$ be a foliation on $X$ which is projectable along $f$ and let $\mathcal G$ be its projection.
   
We define the {\bf ramification divisor of $f$ with respect to $\mathcal F$} to be \[R(f, \mathcal F, \mathcal G) := \sum_{D \subset Y, \epsilon(\mathcal G, D) = 1} f^*(D) - (f^*D)_{{\rm red}}^{\rm  non-inv}\]
where the sum is over all prime divisors on $Y$ and the non-invariant part of $(f^*D)_{{\rm red}}$ 
is considered with respect to $\mathcal F$.

If $R(f, \mathcal F, \mathcal G) = 0$ we say that $f$ is {\bf unramified with respect to $\mathcal F$}.
\end{definition}

\begin{remark}
\label{remarks_on_def}
We make a few simple remarks.
\begin{enumerate}
\item $R(f, \mathcal F, \mathcal G)$ is in fact a finite sum of divisors: indeed, $R(f, \mathcal F, \mathcal G)$ is supported on the locus where 
${\rm d}f\colon T_{\mathcal F} \to f^*T_{\mathcal G}$  is not surjective.

\item If $D \subset Y$ is a $\mathcal G$ invariant divisor, then $f^{-1}(D)$ is a $\mathcal F$ invariant divisor, in particular, 
$R(f, \mathcal F, \mathcal G)$ is an effective divisor.

\item If $T_{\mathcal F} = T_X$ and $T_{\mathcal G} = T_Y$ then $R(f, \mathcal F, \mathcal G) = R(f)$.

\item If $\mathcal F = f^{-1}\mathcal G$, then for any irreducible divisor $D \subset Y$ such that $\epsilon(\mathcal G, D) = 1$ we have that 
any irreducible component of $f^*D$ is not $f^{-1}\mathcal G$-invariant.  In particular, our expression for our ramification divisor simplifies to 
\[
R(f, f^{-1}\mathcal G, \mathcal G) = \sum_{D \subset Y, \epsilon(\mathcal G, D) = 1} f^*D - (f^*D)_{{\rm red}}.
\]

\item If $D$ is a divisor which is not $\mathcal G$ invariant, and $E$ is a component of $f^*D$ which is $\mathcal F$-invariant, then $E$ is contained in the support of $R(f, \mathcal F, \mathcal G)$.

\end{enumerate}

\end{remark}

We are ready to state the main result of this Section.

\begin{proposition}
\label{prop_canonical_comparison}
Consider the following set up.

\begin{itemize}
\item Let $f\colon X \to Y$ be an equidimensional contraction between normal varieties.

\item Let $\cF$ be a projectable foliation on $X$ and let $\cG$ be its projection. 

\item Let $\mathcal H$ be the foliation given by $T_{\mathcal H} = T_{X/Y} \cap T_{\mathcal F}$.
\end{itemize}
Then we may write 
\[
K_{\mathcal F} - f^*K_{\mathcal G} = K_{\mathcal H}+R(f, \mathcal F, \mathcal G)+S(f, \mathcal F, \mathcal G)
\]
where $S(f, \mathcal F, \mathcal G) \ge 0$ is a canonically determined effective divisor and  
has support contained in the locus where ${\rm d}f\colon T_{\mathcal F} \to f^*T_{\mathcal G}$ is not surjective.
We call $S(f, \mathcal F, \mathcal G)$ the {\bf deviation} of $f$ with respect to $\mathcal F$ and $\mathcal G$.
\end{proposition}

\begin{proof}
Since an equality of divisors may be checked away from a codimension $\ge 2$ subset, we may freely assume that $X$ and $Y$ are both smooth and 
that $\mathcal F, \mathcal G, f^{-1}\mathcal G$ and $\mathcal H$ are smooth as well, in particular, $N^*_{\mathcal F}, N^*_{\mathcal G}$ and $N^*_{\mathcal H}$
are all locally free.
Let $\mathcal E$ denote the foliation induced by the fibration $X \to Y$, i.e., $T_{\mathcal E} = T_{X/Y}$.

We therefore have a commutative diagram of morphisms of vector bundles where the rows are exact (and moreover are short exact at the generic point of $X$)
\begin{center}  $(\star)$
\begin{tikzcd}
0 \arrow[r] & T_{\mathcal H} \arrow[r]\arrow[d] & T_{\mathcal F} \arrow[r]\arrow[d] & f^*T_{\mathcal G} \arrow[d] \\
0 \arrow[r] & T_{X/Y} \arrow[r] & T_{f^{-1}\mathcal G} \arrow[r] & f^*T_{\mathcal G}.
\end{tikzcd}
\end{center}

Let $M$ denote the image of $T_{\mathcal F} \to f^*T_{\mathcal G}$ and let $M'$ denote the image of 
$T_{f^{-1}\mathcal G} \to f^*T_{\mathcal G}$. 
Note that $M$ and $M'$ are torsion free coherent sheaves, and so up to removing a closed codimension $\ge 2$ subset from $X$ we may freely assume that $M$ and $M'$ are locally free.
We have an induced  obvious injection $\tau\colon M \to M'$ which is generically an isomorphism hence there is an effective Weil divisor $B$ such that $c_1(M)+A = c_1(M')$, which is supported precisely on the locus where $M \to M'$ is not an isomorphism.  

Notice that if $E$ is an irreducible vertical divisor which is $\mathcal F$-invariant, but not $f^{-1}\mathcal G$ invariant, then $M \to M'$ cannot be an isomorphism at a general point of $E$.
In particular, we have the following 
\begin{claim}
\label{claim_support_of_A}
If $E$ is an irreducible vertical divisor which is $\mathcal F$-invariant, but not $f^{-1}\mathcal G$ invariant,  $E \subset \Supp A$.
\end{claim}

Claim \ref{claim_support_of_A} implies the following inequality of divisors:
\begin{align}
\label{ineq_A}
\sum_{D \subset Y, \epsilon(\mathcal G, D) = 1} (f^*D)_{\rm red} - (f^*D)_{{\rm red}}^{\rm  non-inv} \leq A
\end{align}
where non-invariance is considered with respect to $\mathcal F$.  Indeed, if $D\subset Y$ is  not $\mathcal G$ invariant, then every irreducible component of $(f^*D)_{\rm red}$ is not $f^{-1}\mathcal G$ invariant and hence every component of $(f^*D)_{\rm red} - (f^*D)_{{\rm red}}^{\rm  non-inv}$ is $\mathcal F$ invariant and not $f^{-1}\mathcal G$ invariant.

By definition $R(f, \mathcal F, \mathcal G) = \sum_{D \subset Y, \epsilon(\mathcal G, D) = 1} f^*D - (f^*D)_{{\rm red}}^{\rm  non-inv}$, 
where the non-invariant part is taken with respect to $\mathcal F$, and by Remark \ref{remarks_on_def}.(5) we have
\[R(f, f^{-1}\mathcal G, \mathcal G) = \sum_{D \subset Y, \epsilon(\mathcal G, D) = 1} f^*D - (f^*D)_{{\rm red}}.\]
So we have
\begin{align}
\label{ineq_B}
R(f, \mathcal F, \mathcal G) - R(f, f^{-1}\mathcal G, &\mathcal G) = \\ \notag &\sum_{D \subset Y, \epsilon(\mathcal G, D) = 1} (f^*D)_{\rm red} - (f^*D)_{{\rm red}}^{\rm  non-inv} \leq A
\end{align}
where the last inequality follows by (\ref{ineq_A}).

Next, from the exactness of the rows in Diagram $(\star)$ above we have equalities
\[K_{\mathcal F} =  K_{\mathcal H} - c_1(M)\]
and
\[K_{f^{-1}\mathcal G} = K_{\mathcal E}-c_1(M')\]
from which we deduce that 
\begin{align}
\label{eq_A}
K_{\mathcal F}-K_{\mathcal H} = K_{f^{-1}G}-K_{\mathcal E}+A.
\end{align}

By \cite[Formula 2.1]{Druel17}, cf. \cite[Lemma 5.3]{CS23b} (we remark that both are stated for contractions between algebraic varieties, but apply equally well to contractions between analytic varieties), we know that 
\begin{align}
\label{eq_B}
K_{f^{-1}\mathcal G}- K_{\mathcal E}= f^*K_{\mathcal G}+R(f, f^{-1}\mathcal G, \mathcal G).
\end{align}
Combining \eqref{eq_A} and \eqref{eq_B} yields
\[K_{\mathcal F}-f^*K_{\mathcal G} = K_{\mathcal H}+A+R(f, f^{-1}\mathcal G, \mathcal G).\]

By (\ref{ineq_B}), \[A+R(f, f^{-1}\mathcal G, \mathcal G) \ge R(f, \mathcal F, \mathcal G)\] and so we may define
\[S(f, \mathcal F, \mathcal G) := A+R(f, f^{-1}\mathcal G, \mathcal G)-R(f, \mathcal F, \mathcal G) \geq 0.\] By construction, we have an inclusion  \[\Supp S(f, \mathcal F, \mathcal G) \subset \Supp A \cup \Supp R(f, f^{-1}\mathcal G, \mathcal G) \cup \Supp R(f, \mathcal F, \mathcal G)\] and since each of the three divisors on the right hand side of this inclusion is supported on the locus where $T_{\mathcal F} \to f^*T_{\mathcal G}$ is not surjective our claim about the support of $S(f, \mathcal F, \mathcal G)$ follows.
\end{proof}

\begin{example}
\label{example_deviation}
We illustrate Proposition
\ref{prop_canonical_comparison} with a simple example.
    Consider the projection 
\[
    \begin{matrix}
        p\colon &\mathbb P^1 \times \mathbb A^1 & \rightarrow & \mathbb A^1 \\
        &(z, w) & \mapsto & w
    \end{matrix}
    \]
and fix an integer $k \ge 1$ and  let $\mathcal F$ be the foliation on $\mathbb P^1 \times \mathbb A^1$ defined by the vector field $\partial_z+w^k\partial_w$.  We see that the projection, $\mathcal G$, of $\mathcal F$
along $p$ is the foliation with one leaf, i.e., the tangent sheaf of $\mathcal G$ is $T_{\mathbb A^1}$.

It follows that the point $0 \in \mathbb A^1$ is not $\mathcal G$ invariant, however $\{w = 0\} \subset \mathbb P^1 \times \mathbb A^1$ is $\mathcal F$ invariant and so $R(p, \mathcal F, \mathcal G) = \{w = 0\}$.

Now, consider the obvious morphism
$p^*K_{\mathcal G} \to K_{\mathcal F}$. 
This is generically an isomorphism, but drops rank along the divisor $\{w = 0\}$ and in fact
the morphism vanishes to order $k$ along $\{w = 0\}$.
This shows that $S(p, \mathcal F, \mathcal G) = (k-1)\{w = 0\}$ and that  $K_{\mathcal F} = p^*K_{\mathcal G}+k\{w = 0\}$.

Finally, note that the foliation $\mathcal H$ is the foliation by points on $\mathbb P^1 \times \mathbb A^1$ and so $K_{\mathcal H} = 0$.
In particular it follows that
\[K_{\mathcal F}- p^*K_{\mathcal G} = k\{w =0\} = K_{\mathcal H}+R(p, \mathcal F, \mathcal G)+S(p, \mathcal F, \mathcal G).\]
\end{example}

The following special case of Proposition \ref{prop_canonical_comparison} will be useful for our later applications.

\begin{lemma}
\label{lem_special_case}
Consider the same setup as Proposition \ref{prop_canonical_comparison} with the following  additional assumption. 

\begin{itemize}

\item Let $\Sigma_Y \subset Y$ be a reduced divisor and let $\Sigma_X = f^{-1}(\Sigma)$ considered as a reduced divisor.
Let $\Sigma_Y^{\rm non-inv}$ (resp. $\Sigma_X^{\rm non-inv}$) be the non-invariant part of $\Sigma_Y$ (resp. $\Sigma_X$) with respect to $\mathcal G$ (resp. $\mathcal F$).
\end{itemize}

Then the following hold.
\begin{enumerate}

\item There exists an effective divisor $G \ge 0$ 
such that \[(K_{\mathcal F}+\Sigma_{X}^{\rm non-inv})-f^*(K_{\mathcal G}+
\Sigma_Y^{\rm non-inv}) = K_{\mathcal H}+G+S(f, \mathcal F, \mathcal G).\]

\item Suppose that 
$f\colon X \setminus \Sigma_X \to  Y \setminus \Sigma_Y$ is unramified with respect to $\mathcal F$ and $\mathcal G$.
Then \[(K_{\mathcal F}+\Sigma_{X}^{\rm non-inv})-f^*(K_{\mathcal G}+
\Sigma_Y^{\rm non-inv})) = K_{\mathcal H}+S(f, \mathcal F, \mathcal G).\]
\end{enumerate}
\end{lemma}
\begin{proof}
Observe that we have an inequality 
\[R(f, \mathcal F, \mathcal G) \ge f^*(\Sigma_Y^{{\rm non-inv}}) - \Sigma_X^{\rm non-inv}.\] 
Notice moreover that this inequality is an equality whenever $f\colon X \setminus \Sigma_X \to Y \setminus \Sigma_Y$ is unramified with respect to $\mathcal F$ and $\mathcal G$.  
Both of our claims are then a direct consequence of 
Proposition \ref{prop_canonical_comparison} by taking \[G: = R(f, \mathcal F, \mathcal G) - (f^*(\Sigma_Y^{{\rm non-inv}}) - \Sigma_X^{\rm non-inv}).\]
\end{proof}

\section{Log canonical foliations}\label{sec:LCLF}

In this section we present a relative criterion for log canonicity and explain several consequences of this criterion which will be useful for our characterisation of log canonical singularities.

\subsection{A relative criterion for log  canonicity}
\label{s_rel_crit_lc}

The following theorem is a central input in our characterisation of log canonical foliation singularities.

\begin{theorem}
\label{main_prop}
Consider the following set up.

\begin{itemize}
\item Let $f\colon X \to Y$ be an equidimensional contraction between normal varieties.

\item Let $\mathcal F$ be a projectable foliation on $X$ and let $\mathcal G$ be its projection.

\item Let $\mathcal H$ be the foliation given by $T_{\mathcal H} = T_{X/Y} \cap T_{\mathcal F}$.
\end{itemize}

We make the following additional assumptions.

\begin{enumerate}
\item Suppose that $S(f, \mathcal F, \mathcal G) = 0$.

\item Let $\Sigma_Y \subset Y$ be a reduced divisor and let $\Sigma_X = f^{-1}(\Sigma_Y)$ considered as a reduced divisor.  Suppose that 
$f\colon X \setminus \Sigma_X\to  Y \setminus \Sigma_Y$ is unramified with respect to $\mathcal F$ and $\mathcal G$.

\item Suppose that $(\mathcal G, \Sigma_Y^{{\rm non-inv}})$ is log canonical.

\item Let $\Delta$ be a reduced divisor on $X$.  Suppose 
that $(\mathcal H, \Delta)$ is log canonical.
\end{enumerate}

Then $(\mathcal F, \Delta+\Sigma_X^{{\rm non-inv}})$ is log canonical.
\end{theorem}
\begin{proof}
Let $\alpha\colon \tilde{X} \to X$ be an arbitrary birational morphism.  By 
\cite[Corollary 1]{Hironaka75}
applied to $\tilde{X} \to Y$, up to replacing $\tilde{X}$ by a higher model, we may 
assume that we have a commutative 
diagram

\begin{center}
\begin{tikzcd}
\tilde X \arrow[r, "\alpha"] \arrow[d, "\tilde f"] & X \arrow[d, "f"] \\
\tilde Y  \arrow[r, "\beta"] & Y
\end{tikzcd}
\end{center}

\noindent where $\beta\colon \tilde Y \to Y$ is birational and $\tilde f\colon \tilde X \to \tilde Y$ is an equidimensional contraction.

Let $\Sigma_{\tilde Y}:= \beta_*^{-1}\Sigma_Y+\Exc \beta$,  $\Sigma_{\tilde X}:= \tilde f^{-1}(\Sigma_{\tilde Y})$ (considered as a reduced divisor),
 $\tilde{\mathcal F} := \alpha^{-1}\mathcal F$, $\tilde{\mathcal G} := \beta^{-1}\mathcal G$ and $\tilde{\mathcal H} := \alpha^{-1}\mathcal H$.
Let $(\Exc \alpha)^h$ be the horizontal part of $\Exc \alpha$ with respect to $\tilde f$, i.e., the union of those $\alpha$-exceptional divisors which dominate $\tilde{Y}$.
Let $E$ be the part of $\Exc \alpha$ which is not $\tilde{\mathcal H}$ invariant.  Note that $E \subset (\Exc \alpha)^h$ and that $E \subset (\Exc \alpha)^{\rm non-inv}$ where non-invariance
is considered with respect to $\tilde{\mathcal F}$.

Observe that
 we have $\tilde{f}^{-1}(\Exc \beta) \le \Exc \alpha$ and
 so we have an inequality
\begin{align}
\label{excep_inequality}
(\alpha^*(\Sigma_X) &+ \Exc \alpha)_{\rm red}  \\ 
\notag &= (\alpha^{*}(f^{*}\Sigma_Y) + \Exc \alpha)_{\rm red} \\
\notag &= (\tilde{f}^{*}(\beta^{*}\Sigma_Y) + \Exc \alpha)_{\rm red}  \\
\notag &\ge (\tilde{f}^{*}(\beta^{*}\Sigma_Y)+ \tilde{f}^{*}(\Exc \beta))_{\rm red}  \\ 
\notag &= f^{-1}(\Sigma_{\tilde{Y}}) = \Sigma_{\tilde{X}}
\end{align}
where the penultimate equality holds because $(\beta^{*}\Sigma_Y)+ \Exc \beta$ and $\Sigma_{\tilde{Y}}$ have the same support (we emphasise that in (\ref{excep_inequality}) all divisors are taken to be reduced).
Since $\alpha^*\Sigma_X+\Exc \alpha$ and $\alpha_*^{-1}\Sigma_X+\Exc \alpha$ have the same support we deduce from (\ref{excep_inequality}) inequality of divisors 
\begin{align}
\label{excep_inequality2}
\alpha_*^{-1}\Sigma_X+\Exc \alpha \ge \Sigma_{\tilde X}.
\end{align} 
Since $\Sigma_{\tilde X}$ contains no horizontal divisors in its support, (\ref{excep_inequality2}) in turn implies that 
 \begin{align}
 \label{ineq_a}
 \alpha_*^{-1}\Sigma_X+\Exc \alpha \ge \Sigma_{\tilde X}+(\Exc \alpha)^h.
\end{align}
Taking the non-invariant parts with respect to $\tilde{\mathcal F}$ of (\ref{ineq_a}) and using the fact that \[E \leq (\Exc \alpha)^{h, {\rm non-inv}}\] and \[(\alpha_*^{-1}\Sigma_X)^{\rm non-inv} = \alpha_*^{-1}(\Sigma_X^{\rm non-inv})\] (note that this equality holds because $\alpha$ is an isomorphism at the generic points of $\Supp \Sigma_X$) we see that
\begin{align}
\label{ineq_1}
 \Sigma_{\tilde{X}}^{\rm non-inv}+E \le &(\alpha_*^{-1}\Sigma_X+\Exc \alpha)^{\rm non-inv} \\
\notag  & = \alpha_*^{-1}\Sigma_X^{\rm non-inv}+(\Exc \alpha)^{\rm non-inv}.
\end{align}

Since $\alpha$ was arbitrary, to show that $(\mathcal F, \Delta+\Sigma^{\rm non-inv}_X)$ is log canonical it suffices to demonstrate the following inequality:
\begin{align}
\label{ineq_lc}
0 \leq (K_{\tilde{\mathcal F}}+\alpha_*^{-1}\Delta+\alpha_*^{-1}\Sigma^{\rm non-inv}_X+&(\Exc \alpha)^{\rm non-inv}) - \\ 
\notag &\alpha^*(K_{\mathcal F}+\Delta+\Sigma_X^{\rm non-inv}).
\end{align}
By (\ref{ineq_1}), we see that (\ref{ineq_lc}) is implied by the inequality

\begin{align}
(K_{\tilde{\mathcal F}}+\alpha_*^{-1}\Delta+\Sigma_{\tilde{X}}^{\rm non-inv}+E) - \alpha^*(K_{\mathcal F}+\Delta+\Sigma_X^{\rm non-inv}) \ge 0
\end{align}
which we will now prove.

By hypotheses (1) and (2) of the Proposition we may apply Lemma \ref{lem_special_case}.(2) to $\mathcal F, \mathcal G, \mathcal H$ and $\Sigma_Y$ to see that we have an equality
\begin{align}
\label{eq_1}
K_{\mathcal F}+\Sigma^{\rm non-inv}_X+\Delta = (K_{\mathcal H}+\Delta)+f^*(K_{\mathcal G}+\Sigma^{\rm non-inv}_Y).
\end{align}
Note that $\tilde{\mathcal H}$ is also the foliation given by $T_{\tilde{\mathcal F}} \cap T_{\tilde{X}/\tilde{Y}}$.  Indeed, this equality holds over  Zariski open subset of $\tilde{X}$ where $\alpha$ is an isomorphism.  Since a foliation is uniquely determined by its restriction to any Zariski open subset we see that this equality holds on all of $\tilde{X}$.
We may therefore apply Lemma \ref{lem_special_case}.(1) to $\tilde{\mathcal F}, \tilde{\mathcal G}, \tilde{\mathcal H}$ and $\Sigma_{\tilde{Y}}$ 
to deduce an equality

\begin{align}
\label{eq_2}
(K_{\tilde{\mathcal F}}+\alpha_*^{-1}\Delta+\Sigma_{\tilde{X}}^{\rm non-inv}+E) = \\
\notag (K_{\tilde{\mathcal H}}+\alpha_*^{-1}\Delta+E)+\tilde{f}^*(K_{\tilde{\mathcal G}}+&\Sigma_{\tilde{Y}}^{\rm non-inv})+G+S(\tilde f, 
\tilde{\mathcal F}, \tilde{\mathcal G})
\end{align}
where $G \ge 0$.

By assumption, $(\mathcal H, \Delta)$ is log canonical and so we have
\begin{align}
\label{lc1}
(K_{\tilde{\mathcal H}}+\alpha_*^{-1}\Delta+E) - \alpha^*(K_{\mathcal H}+\Delta) = A_1 \ge 0
\end{align}
(recall that $E$ was defined to be the non-invariant part of $\Exc \alpha$ with respect to $\tilde{\mathcal H}$).  
By assumption,  $(\mathcal G, \Sigma^{\rm non-inv}_Y)$ is log canonical and so
we have 
\begin{align}
\label{lc2}
(K_{\tilde{\mathcal G}}+\Sigma_{\tilde{Y}}^{\rm non-inv}) - \beta^*(K_{\mathcal G}+\Sigma^{\rm non-inv}_Y) = A_2 \ge 0
\end{align}
(recall that $\Sigma_{\tilde{Y}}^{\rm non-inv} = \beta_*^{-1}\Sigma_Y^{\rm non-inv}+\Exc \beta^{\rm non-inv}$).

By applying our equalities (\ref{eq_1}) and (\ref{eq_2})
we have 
\begin{align*}
(K_{\tilde{\mathcal F}}+\alpha_*^{-1}\Delta+\Sigma_{\tilde{X}}^{\rm non-inv}+E)  - \alpha^*(K_{\mathcal F}+\Delta+\Sigma^{\rm non-inv}_X) = \\
((K_{\tilde{\mathcal H}}+\alpha_*^{-1}\Delta+E) - \alpha^*(K_{\mathcal H}+&\Delta))+ \\
\tilde{f}^*((K_{\tilde{\mathcal G}}+\Sigma_{\tilde{Y}}^{\rm non-inv}) - \beta^*(K_{\mathcal G}+&\Sigma^{\rm non-inv}_Y)) + \\ G+S(\tilde f, 
\tilde{\mathcal F}, \tilde{\mathcal G}).
\end{align*}
Next, applying (\ref{lc1}) and (\ref{lc2}) we can rewrite the last expression as
\begin{align*}
((K_{\tilde{\mathcal H}}+\alpha_*^{-1}\Delta+E) - \alpha^*(K_{\mathcal H}+\Delta))+ \\
\tilde{f}^*((K_{\tilde{\mathcal G}}+\Sigma_{\tilde{Y}}^{\rm non-inv}) - \beta^*(K_{\mathcal G}+\Sigma^{\rm non-inv}_Y) +
\\ G +S(\tilde f, 
\tilde{\mathcal F}, \tilde{\mathcal G})&= \\
A_1+\tilde{f}^*A_2+G+&S(\tilde f, \tilde F, \tilde G).
\end{align*}

Since $A_1+\tilde{f}^*A_2+G +S(\tilde f, 
\tilde{\mathcal F}, \tilde{\mathcal G})\ge 0$ we deduce that 
\[
(K_{\tilde{\mathcal F}}+\alpha_*^{-1}\Delta+\Sigma_{\tilde{X}}^{\rm non-inv}+E)  - \alpha^*(K_{\mathcal F}+\Delta+\Sigma^{\rm non-inv}_X) \ge 0
\]
as required.
\end{proof}

\begin{example}
    The condition that $S(f, \mathcal F, \mathcal G) = 0$ is necessary, as can be seen in the following example.  Let us use the notation of Examples \ref{example_deviation}, and consider the affine chart on $\mathbb P^1 \times \mathbb A^1$
    with local coordinate on $\mathbb P^1$ given by $\zeta = \frac{1}{z}$.  On this coordinate chart $\mathcal F$ can be defined by the vector field 
    $\zeta^2\partial_{\zeta}+w^k\partial_w$.  This vector field is log canonical if and only if $k = 1$, equivalently $S(p, \mathcal F, \mathcal G) = 0$.
\end{example}

\subsection{Applications of Theorem \ref{main_prop}}

 We now collect several applications of our relative log canonicity criterion, Theorem \ref{main_prop}.

\begin{proposition}
    Let $X$ be a smooth variety, let $\Delta$ be a reduced simple normal crossings divisor on $X$ and let $\mathcal F$ be a foliation on $X$.  Suppose that $\mathcal F$ is log smooth with respect to $(X, \Delta)$, i.e., $T_{\mathcal F} \cap T_X(-\log \Delta) \subset T_X(-\log \Delta)$ is a sub-bundle.  Then $(\mathcal F, \Delta^{\rm non-inv})$ is log canonical.
\end{proposition}
\begin{proof}
    The proof is similar to \cite[Lemma 3.10]{AD13}, but for the reader's convenience we explain the argument in the logarithmic case here.

        Let $\mu\colon Y \to X$ be a bimeromoprhic modification and let $\Xi = \mu_*^{-1}\Delta+\Exc \mu$.  Perhaps replacing $Y$ by a higher model we may assume that $(Y, \Xi)$ is an snc pair.  
    Let $r= \dim U$ and consider the (logarithmic) Pfaff field associated to $\mathcal F$, namely 
    \[\Omega_{X}^r(\log \Delta) \xrightarrow{\phi} \mathcal O(K_{\mathcal F}+\Delta^{\rm non-inv}) \to 0\]
    (note that surjectivity holds because $\mathcal F$ is log smooth)
    and the (logarithmic) Pfaff field associated to $\mathcal G :=\mu^{-1}\mathcal F$, namely
    \[\Omega_Y^r(\log \Xi) \xrightarrow{\psi} \mathcal O(K_{\mathcal G}+\Xi^{{\rm non-inv}}).\]

Since $(X, \Delta)$ is snc we have a natural morphism $\rho\colon \mu^*\Omega^r_{X}(\log \Delta) \to \Omega^r_X(\log \Xi)$ and if 
$N = \ker \phi$ observe that the image of $\phi^*N$ under $\rho$
is contained in $\ker \psi$.  Since $\mu^*N$ is equally the kernel of the surjective morphism \[\mu^*\Omega_{X}^r(\log \Delta) \xrightarrow{\mu^*\phi} \mu^*\mathcal O(K_{\mathcal F}+\Delta^{{\rm non-inv}})\] it follows that we have a non-zero morphism \[\mu^*\mathcal O(K_{\mathcal F}+\Delta^{{\rm non-inv}}) \to \mathcal O(K_{\mathcal G}+\Xi^{{\rm non-inv}})\]  equivalently, $(K_{\mathcal G}+\Xi^{{\rm non-inv}}) - \mu^*(K_{\mathcal F}+\Delta^{{\rm non-inv}}) \ge 0$. Since $\mu$ may be taken to be an arbitrary morphism it follows that $(\mathcal F, \Delta^{{\rm non-inv}})$ is log canonical as claimed.
\end{proof}

As a special case of the above Proposition we have 
\begin{corollary}
    \label{lem_smooth_snc_lc}
    Let $U, V$ be smooth varieties, let $\Delta_U$ be a reduced simple normal crossings divisor on $U$ and let $\mathcal F$ be the foliation on $U \times V$ induced by the projection $q\colon U\times V \to V$, and let $p\colon U \times V \to U$ be other projection.

    Then the pair $(\mathcal F, \Delta:= p^*\Delta_U)$ is log canonical.
\end{corollary}

\begin{lemma}
\label{lem_product_lc}
Let $U$ be a smooth variety, let  $V$ be a normal variety, let 
$\mathcal F_V$ be a foliation on $V$
and let $\Delta_U \ge 0$ (resp. $\Delta_V \ge 0$) be a reduced divisor on $U$ (resp. $V$)
such that $(U, \Delta_U)$ is an snc pair (resp. $(\mathcal F_V, \Delta_V)$) is log canonical.

Let $\mathcal F$ be the foliation defined by the sheaf  $p_U^*T_U \oplus p_V^*T_{\mathcal F_V} \subset T_{U\times V}$.
Then $(\mathcal F, p_U^*\Delta_U+p_V^*\Delta_V)$
is log canonical.
\end{lemma}
\begin{proof}
We begin with two steps which reduce us to the case where $U$ is projective.  First, by Proposition \ref{prop:algebraictoanalytic} we may freely replace $U$ by a Euclidean neighbourhood of any point and so we may assume that $(U, \Delta_U) \cong (\mathbb D^n, \{z_1\cdot \dots \cdot z_m = 0\})$.  Next, note that we can naturally embed $(\mathbb D^n, \{z_1\cdot \dots \cdot z_m = 0\})$ inside the projective snc pair $(\mathbb P^n, \{Z_1\cdot \dots \cdot Z_m = 0\})$ and another application of Proposition \ref{prop:algebraictoanalytic} shows that we can replace $U$ by this compactification, and so without loss of generality we may assume that $U$ is projective.

We now aim to apply Theorem \ref{main_prop} here, so we verify that the hypotheses of Theorem \ref{main_prop} hold by taking $X = U\times V$, $Y = V$, 
$\mathcal F = U \times \mathcal F_V$, $\Delta = \Delta_U$ and $(\mathcal G, \Sigma_Y) = (\mathcal F_V, \Delta_V)$.

We first note that  $R(p_V, U \times \mathcal F_V, \mathcal F_V) = S(p_V, U \times \mathcal F_V, \mathcal F_V) = 0$.  Indeed, these divisors are supported on the locus where
${\rm d}p_V\colon T_{U \times \mathcal F_V} \to p_V^*T_{\mathcal F_V}$ fails to be surjective.  But since $T_{U \times \mathcal F_V} = p_U^*T_U \oplus p_V^*T_{\mathcal F_V}$ and ${\rm d}p_V$ is simply projection onto the second coordinate, it is clear that ${\rm d}p_V$ is surjective and hence $R(p_V, U \times \mathcal F_V, \mathcal F_V) = S(p_V, U \times \mathcal F_V, \mathcal F_V) = 0$
as required.

Next, notice that $T_{\mathcal H} = T_{U\times \mathcal F_V} \cap T_{U\times V/V} = p_U^*T_U$.  By Corollary \ref{lem_smooth_snc_lc} $(\mathcal H, p_U^*\Delta_U)$ is log canonical.

Next, since $(\mathcal F_V, \Delta_V)$ is log canonical no component of $\Delta_V$ is $\mathcal F_V$ invariant, i.e. $\Delta_V^{\rm non-inv} = \Delta_V$, and since $p_V$ has no multiple fibres it follows that $p_V^*\Delta_V =p_V^{-1}(\Delta_V)$.  Proposition \ref{main_prop} then applies to show that $(U \times \mathcal F_V, p_U^*\Delta_U+p_V^*\Delta_V)$ is log canonical, as required.
\end{proof}

\begin{remark}
\label{rem_prod_lc}
We remark that the above proof in fact shows a slightly stronger claim.  Using notation as above, if $(\mathcal F_U, \Delta_U)$ is a foliated pair which admits an extension to some projective compactification of $U$ as a log canonical pair, then $(p_U^*T_{\mathcal F_U}\oplus p_V^*T_{\mathcal F_V}, p_U^*\Delta_U+p_V^*\Delta_V)$ is log canonical.
In particular, this holds in the case where $\mathcal F_U = \{0\}$ and $\Delta_U = 0$.
\end{remark}

\begin{lemma}
\label{lem_pullback_nonlc}
    Let $X$ be a variety, let $Z$ be a smooth variety and let $\mathcal F$ be a foliation on $X$ let and let $\Delta \ge 0$ be a $\mathbb Q$-divisor.  Suppose that $K_{\mathcal F}+\Delta$ is $\mathbb Q$-Cartier and $(\mathcal F, \Delta)$ is not log canonical.  Let $p\colon X \times Z \to X$ be the projection.
    Then $(p^{-1}\mathcal F, p^*\Delta)$ is not log canonical.
\end{lemma}
\begin{proof}
    By assumption there exists a birational modification $\beta\colon X' \to X$ such that $\beta$ extracts a divisor $E$ of log discrepancy $<0$, i.e., $a(E, \mathcal F, \Delta) = m_E((K_{\beta^{-1}\mathcal F}+\beta_*^{-1}\Delta) - \beta^*(K_{\mathcal F}+\Delta))<\epsilon(E)$.

    Let $q\colon X\times Z \to Z$, $p'\colon X'\times Z$ and $q'\colon X' \times Z \to Z$ be the projections and 
  observe that  
  \begin{align}
  \label{lem_nonlcpullback1}
      K_{p^{-1}\mathcal F} = p^*K_{\mathcal F}+q^*K_Z
  \end{align} and 
  \begin{align}
  \label{lem_nonlcpullback2}
  K_{(p')^{-1}\beta^{-1}\mathcal F} = (p')^*K_{\beta^{-1}\mathcal F}+(q')^*K_Z.\end{align}

  If we set $\alpha := \beta \times {\rm id}$, then 
  \begin{align*}
  a(E\times Z, p^{-1}\mathcal F, p^*\Delta) &= m_{E\times Z}((K_{(p')^{-1}\beta^{-1}\mathcal F}+(p')^*\beta_*^{-1} \Delta)- \alpha^*(K_{p^{-1}\mathcal F}+p^*\Delta))\\
  &= m_{E\times Z}((p')^*((K_{\beta^{-1}\mathcal F}+\beta_*^{-1}\Delta) - \beta^*(K_{\mathcal F}+\Delta)) \\&<\epsilon(E) = \epsilon(E\times Z)
  \end{align*}
  where the last equality follows from \eqref{lem_nonlcpullback1} and \eqref{lem_nonlcpullback2}.
  This shows that $(p^{-1}\mathcal F, p^*\Delta)$ is not log canonical.
\end{proof}

\begin{lemma}\label{lem:LFandFTransverse}
Let $X$ be a smooth variety, let $\mathcal F$ be a foliation on $X$ and let $\Sigma \ge 0$ be a reduced divisor such that $(\mathcal F, \Sigma)$ is log canonical.
Suppose $\Delta$ is an irreducible divisor which is transverse to $(\mathcal F, \Sigma)$.
Then $(\mathcal F, \Sigma+\Delta)$ is log canonical.
\end{lemma}

\begin{proof}
Since this is a local property, it is enough to argue in a neighbourhood of a closed point $\pa \in \mbox{Supp}(\Delta)$. Since $\Delta$ is $(\cF, \Sigma)$-transverse, we can find analytic coordinates $(x,y) = (x,y_2,\ldots,y_n)$ centred at $\pa$ and defined in a polydisc $U:= \mathbb{D} \times \mathbb{D}^{n-1}$ such that:
\[
T_{\cF} \cdot \cO_{U} = \mbox{Span}_{\cO_U}\{ \partial_x,\nabla_2,\ldots, \nabla_r\}, \quad \Delta = (x=0), \quad \Sigma = \mathbb D \times \Sigma'  
\]
where $\nabla_i$ are all $(x,\partial_x)$-free derivations, that is, $[\nabla_j,\partial_x]=0$ and $\nabla_j(x)=0$, cf. \cite[Definition 3.3.2]{ABTW}.
Now, set
\[
B := \mathbb{D}^{n-1}, \quad  Z := \mathbb{P}^1 \times B, \quad \varphi : Z \to B
\]
where $\varphi$ is the natural projection onto $B$, which is, in particular, a smooth contraction. Let $\cG$ be the restriction of the foliation $\cF$ to $\Delta$, which is a well-defined foliation over $B$.

Note that $U$, $\Delta$ and $\cF$ admits natural embedding into $Z$; moreover, the foliation $\cF$ can be extended into a log canonical foliation over $Z$ given by $T\mathbb{P}^1 \times \cG$. By Proposition \ref{prop:algebraictoanalytic} we may assume that $\cF$ is this extended foliation.

Now, note that $T_{Z/B} = T \mathbb{P}^1 \times \{0\}$ gives rise to a foliation $\cH$; it is easy to check that $(\cH,\Delta)$ is a log canonical pair in $Z$. Moreover, by Lemma \ref{lem_pullback_nonlc}, as $(\cF, \Sigma)$ is log canonical, so is $(\cG, \Sigma')$. Moreover, since $\cF = \varphi^{-1}(\cG)$, and $\varphi$ is a smooth morphism, we conclude that $S
(\varphi,\cF,\cG) = 0$.
Finally, we apply Proposition \ref{main_prop} to conclude that $(\cF,\Sigma+\Delta)$ is log canonical.
\end{proof}

\section{Characterization of log canonical locally free foliations}

\subsection{Splittings}
Before stating our main result we need to recall some basic notions.

Let $(0 \in \mathbb C^n, \mathcal{F},E)$ be a germ of a logarithmic foliation. Let $\mathcal{O}_n :=\mathcal{O}_{\mathbb{C}^n,0}$ and 
\[
\mbox{dim}\, \mathcal{F}(0) = d \geq 0, \quad \mbox{rank}(\mathcal{F}) = r\geq d.
\]
Note that, by the definition of locally free, we may write:
\[
T_{\mathcal{F}} = \oplus_{i=1}^r \partial_i \, \cO_n
\]
where $\partial_i$ are $\cO_n$-derivations which may be singular or regular.

In what follows, we provide a characterization of log canonical locally free foliations in terms of the first order approximation of $\cF$ at $0$. 
We start by essentially reducing the problem to singular foliations. More precisely, we recall the classical notion of splitting:

\begin{definition}\label{def:Splitting}
   A local splitting of $(0 \in \mathbb C^n, \mathcal F, E)$ is a direct sum decomposition of $T_{\mathcal F}$ into two involutive sub-distributions
   \[
\mathcal{F} = \Freg \oplus \Fsing
\]
(equivalently, we have the following decomposition of tangent sheaves $T_{\mathcal F} = T_{\Freg}\oplus T_{\Fsing}$)
 where $\Freg$ is regular and $\Fsing$ is singular (i.e., $\mbox{dim}(T_{\mathcal F}(0)) = \mbox{rank}\, \Freg$ and $\mbox{dim}(T_{\Fsing}(0)) = 0$) satisfying the following local triviality condition: there exists a Euclidean coordinate system 
\(
(x,y) = (x_1,\ldots,x_d,y_1,\ldots,y_{n-d})
\) 
centred at the origin such that:
\begin{enumerate}
\item Presentation:
\[
T_{\Freg} = \oplus_{i=1}^d \partial_{x_i} \,\cO, \quad \text{ and } \quad T_{\Fsing} = \oplus_{i=1}^s \nabla_i \,\cO,
\]
where $\nabla_j$ is a singular vector-field germ; 
\item Commutation and $(x_i,\partial_{x_i})$-independence: For all $i=1,\ldots,d, \, j=1,\ldots, s$, the generators satisfy:
\[
\nabla_j(x_i)\equiv 0 \quad \text{ and } \quad [\nabla_j,\partial_{x_i}]\equiv 0.
\]
\end{enumerate}
\end{definition}

We recall that a splitting of $(0 \in \mathbb C^n, \cF, E)$ always exists, 
see e.g. \cite[Theoreme 1.1]{Cerveau79}.

\begin{definition}[Auxiliary class]\label{def:Caux}
We say that logarithmic foliated manifold $(X,\cF,E)$ belongs to $\cC_{\mathrm{aux}}$ if, for every point
$\pa\in X$, the germ
\(
T_{\cF, \pa} 
\)
is locally free and admits a local splitting
\[
\cF_{\pa} =
\Freg_{\pa} \oplus \Fsing_{\pa},
\]
as in Definition \ref{def:Splitting}, such that the first-order Lie algebra
\[
\mathfrak F^{\mathrm{Sing}}_1(\pa)
:=
j^1_{\pa}\bigl(T_{\Fsing}(\pa)\bigr)
\subseteq \mathfrak{gl}(T_X(\pa))
\]
satisfies $\dim_{\mathbb C}\mathfrak F^{\mathrm{Sing}}_1(\pa) =\mbox{rank}~\cF^{\mathrm{Sing}}_{\pa}$, and contains no non-zero nilpotent element.
\end{definition}
\begin{remark}
In particular, under the above notation, it follows from Levi's decomposition and Lie's Theorem, that $\mathfrak F^{\mathrm{Sing}}_1(\pa)$ is an abelian Lie algebra. 
\end{remark}

Let us first note that whether or not $(X, \mathcal F, E)$ belongs to $\mathcal C_{{\rm aux}}$ is independent of the choice of splitting.

\begin{lemma}
   Suppose that $(X,\cF,E) \in \cC_{\mathrm{aux}}$ and let $\pa \in X$. Then, for any local splitting $\cF_{\pa} = \Freg_{\pa}\oplus \Fsing_{\pa}$, we have $(X, \cF^{\Sing}_{\pa}, E) \in \cC_{\mathrm{aux}}$.
\end{lemma}
\begin{proof}
By hypothesis, we know that there exists a splitting, that is, coordinates $(x,y)$ and presentation:
\[
\Freg = \oplus_{i=1}^d \partial_{x_i} \,\cO_{X,\pa}, \quad \text{ and } \quad \Fsing = \oplus_{i=1}^s \nabla_i \,\cO_{X,\pa},
\]
satisfying the conditions of Definition \ref{def:Caux}. Consider a different splitting, say coordinates $(z,w)$, and presentation:
\[
\widetilde{\cF}^{{\rm Reg}} = \oplus_{i=1}^d \partial_{z_i} \,\cO_{X,\pa}, \quad \text{ and } \quad \widetilde{\cF}^{{\rm Sing}} = \oplus_{i=1}^s \widetilde{\nabla}_i \,\cO_{X,\pa}.
\]
Denote by $\partial_x = (\partial_{x_1},\ldots,\partial_{x_d})$ and $\nabla = (\nabla_1,\ldots, \nabla_s)$, and similarly $\partial_z$ and $\widetilde{\nabla}$.
Since these derivations form two bases of $T_{\cF, \pa}$, we can write their change of basis as:
\[
\left(\begin{matrix}
    \partial_z\\
    \widetilde{\nabla}
\end{matrix}\right) = \left(\begin{matrix}
    A_{11} & A_{12}\\
    A_{21} & A_{22}
\end{matrix}\right) \left(\begin{matrix}
    \partial_x\\
    \nabla
\end{matrix}\right)
\]
where the matrices $A_{ij}$ take coefficients in $\cO_{X,\pa}$. Note that $A_{21}(\pa)\equiv 0$ and $\det(A_{11}(\pa))\neq 0$, $\det(A_{22}(\pa))\neq 0$. This implies that:
\[
j^1_{\pa}(\widetilde{\nabla}) = j^1_{\pa}(A_{21})\partial_x + A_{22}(\pa)j^1_{\pa}(\nabla).
\]
Now, fix a linear combination $\widetilde{\nabla}_{\lambda} = \sum_{i=1}^s \lambda_i (\widetilde{\nabla}_i)$ with $\lambda = (\lambda_1,\ldots,\lambda_s) \in \mathbb{C}^s\setminus \{0\}$, we have that:
\[
j^1_{\pa}(\widetilde{\nabla}_\lambda) = \lambda^{tr} \cdot j^1(A_{21}) \cdot  \partial_x + \lambda^{tr} \cdot A_{22}(\pa) \cdot  j^1(\nabla).
\]
Since $\lambda^{tr} \cdot A_{22}(\pa) \cdot  j^1_{\pa}(\nabla)$ admits a non-zero eigenvalue, by hypothesis, and the associated eigenvector does not involve elements of $\partial_x$, we conclude that $j^1_{\pa}(\widetilde{\nabla}_\lambda)$ is non-nilpotent.
\end{proof}

\subsection{Main result}

We can now state the main result of this section.

\begin{theorem}\label{th:CharacterizationSingular2}
Let $(\pa \in X, \mathcal F, E)$ be a germ of a logarithmic foliations such that
$T_{\mathcal F}$ is locally free.
The following are equivalent:
\begin{enumerate}
    \item The germ $\mathcal{F}$ is log canonical.

\item The germ $\mathcal F$ is in the class $\mathcal C_{\rm aux}$.

\end{enumerate}
Moreover, these conditions imply that the first order Lie algebra $\mathfrak{F}_1$ is abelian.
\end{theorem}

\begin{remark}
In particular, if $\cF$ is log canonical and locally free at $\pa$, then the Lie algebra $j^1_{\pa}(\cF) = \mathfrak{F}_{\pa}$ is commutative. The linear algebra Lemma \ref{lem:SolvableCommutative} below, is a first step towards a theory of first order normal forms for $\cF_{\pa}$.
\end{remark}

The following Proposition shows that in fact the log canonicity of $\mathcal F$
is equivalent to the log canonicity of $\Fsing$.

\begin{proposition}\label{th:CharacterizationGeneral}
Let $(\pa \in X, \mathcal{F}, E)$ be a germ of a logarithmic foliation such that $T_{\mathcal F}$ is locally free. The following are equivalent:
\begin{enumerate}
    \item The germ $(\pa \in X, \mathcal{F}, E)$ is log canonical;
    \item There exists a splitting $\mathcal{F} = \Fsing \oplus \Freg$ such that $\Fsing$ is log canonical;
    \item For every splitting, the distribution $\Fsing$ is log canonical.
\end{enumerate}
\end{proposition}
\begin{proof}
The implication $(3) \implies (2)$ is obvious. 

The implication $(2) \implies (1)$ follows from Lemma \ref{lem_product_lc}. 

Finally, we verify that  $(1) \implies (3)$.  In fact we will show the contrapositive, so let us assume there is some splitting such that $\Fsing$ is not log canonical, and we will deduce from this that $\mathcal F$ is not log canonical.

Via the system of coordinates guaranteed by our splitting we may write 
$\mathbb D^n = \mathbb D^d \times \mathbb D^{n-d}$ with coordinates $(x_1, \dots, x_d, y_1, \dots y_{n-d})$ and projections $p\colon \mathbb D^n \to \mathbb D^d$ and $q\colon \mathbb D^n \to \mathbb D^{n-d}$.
 
The vector fields $\nabla_1, \dots, \nabla_s$ define a foliation $\mathcal G$ on $\mathbb D^{n-d}$
which satisfies
\begin{align} 
\label{splitting_sing}
T_{\Fsing} = 0 \oplus q^*T_{\mathcal G}
\end{align}

Since $\Fsing$ is not log canonical, we see from 
Lemma \ref{lem_product_lc} and Remark \ref{rem_prod_lc} 
and \eqref{splitting_sing}
that $\mathcal G$ is not log canonical.  Lemma \ref{lem_pullback_nonlc} then implies that $\mathcal F$ is not log canonical, as required.
\end{proof}

\begin{example}
This example explains the importance of working with splittings.
    Consider the foliation $\mathcal F$ on $\mathbb C^3$ generated by
    \[
    \partial_1 = \partial_x, \quad \partial_2 = x\partial_x + y^2\partial_y + z^2\partial_z
    \]
    Note that $\partial_1$ is regular and  $\partial_2$ is singular and such that $j^1(\partial_0) = X_0 \in \mathfrak{gl}(T_0X)$ is non-nilpotent. Nevertheless, it is not log canonical. In fact, the above presentation is not a splitting. Consider instead:
    \[
    \partial_2 = \partial_2 - x\partial_1 = y^2\partial_y + z^2\partial_z
    \]
    and we conclude that $\mathcal F$ is not log canonical.
\end{example}

\begin{lemma}
\label{lem:straighteningout}
Let $(\pa \in X, \mathcal F, E)$ be a germ of a logarithmic foliation such that $T_{\mathcal F}$ is locally free. Suppose that there exists a singular derivation $\partial_0 \in T_{\cF}$, which can be completed into a basis for $T_{\cF}$, and whose linear part $j^1(\partial_0) \in \mathfrak{gl}(T_X(0))$ is nilpotent. 

Then, for every splitting $\mathcal{F} = \Freg \oplus \Fsing$, there exists a non-zero singular derivation $\nabla \in  T_{\Fsing}$, given by a linear combination of a basis of $T_{\Fsing}$, whose linear part $j^1(\nabla) \in \mathfrak{gl}(T_X(0))$ is nilpotent.
\end{lemma}
\begin{proof}
Fix a splitting $\mathcal{F} = \Freg \oplus \Fsing$ with respect to coordinates $(x,y)$ and presentation
\(
T_{\Freg} = \oplus_{i=1}^d \partial_{x_i} \,\cO, \text{ and } T_{\Fsing} = \oplus_{i=1}^s \nabla_i \,\cO.
\)
Since $\partial_0\in T_{\cF}$, we have that:
\[
\partial' = \partial_0 - \sum_{i=1}^d \partial_0(x_i)\partial_{x_i} \in T_{\cF},
\]
is such that $\partial'(x_i) =0$, for all $i=1,\ldots,d$. Moreover, the matrix of $j^1(\partial')$ is obtained from that of $j^1(\partial_0)$ by replacing the corresponding columns by zero. In particular, its linear part $j^1(\partial')$ is nilpotent. Next, by construction:
\[
\partial' = \sum_{i=1}^s \mu_i(x,y) \nabla_i(y)
\]
for suitable functions $\mu_i \in \cO$. Since $\partial_0$, hence $\partial'$, can be completed into a basis for $\cF$, we conclude that the vector $(\mu_1(0),\ldots, \mu_s(0))\neq 0$. Finally, since:
\[
j^1(\partial') = \sum_{i=1}^s \mu_i(0) j^1(\nabla_i)
\]
we conclude that $\nabla = \sum_{i=1}^s \mu_i(0) \nabla_i \in T_{\Fsing}$ is such that $j^1(\nabla) = j^1(\partial')$ and, hence, has nilpotent linear part.
\end{proof}

\subsection{Proof of Theorem \ref{th:CharacterizationSingular}:  $(1) \implies (2)$}
We prove the contrapositive of the result, by induction on the rank of $\cF$.

\medskip
\noindent
\emph{Rank $1$:} The rank $1$ case follows from McQuillan-Panazzolo \cite{McQP}.
Before proceeding we make note of one additional feature of the rank one case which will be used in the rank $r>1$ case.

\begin{claim}
\label{claim_blow_up_points}
   Let $\nabla$ be a vector field which is singular at $\pa$ and such that the linear part of $\nabla$ is nilpotent.  Then there exists a sequence of blow ups in points which extracts a divisor of log discrepancy $<0$. 
\end{claim}
This is explained in the proof of \cite[Fact I.1.10]{McQ01}, but for the reader's convenience we reproduce the argument here.

\begin{proof}
    Up to a change of coordinates we may assume that the linear part of $\nabla$ is in Jordan normal form and so we may write 
    \[\nabla = \sum_{i = 1}^{n-1} \varepsilon_ix_{i}\partial_{x_{i+1}}+\sum_{j = 1}^n\sum_{|I| \ge 2} a_{Ij}x^I\partial_{x_j}\]
    where $\varepsilon_i \in \{0, 1\}$ and $a_{Ij} \in \mathbb C$.

    In the case where the linear part of $\nabla$ is $ = 0$ it is easy to see that a single blow up at $\pa$ extracts a divisor of log discrepancy $<0$, and we leave this verification to the reader.

    So suppose that the linear part of $\nabla$ has rank $= r \ge 1$. We proceed by ascending induction on the dimension of the $0$-eigenspace of the linear part.  For simplicity, let us assume that $\varepsilon_i = 1$ for all $i \in \{1, \dots, n-1\}$, i.e., the $0$-eigenspace of the linear part is one dimensional (the general case follows from a similar calculation).
    Let us consider the $x_n \neq 0$ chart of blow up at $\pa$
    where the blow up is given by $x_n = \xi_n$ and $x_i = \xi_n\xi_i$ for $1 \le i \le n-1$.
Let $\pa'$ be the origin in this new coordinate system.  A direct calculation shows that the pull-back of $\nabla$ can be written near $\pa'$ as 
\begin{align*}
(\sum_{i = 1}^{n-2}\varepsilon_i\xi_i\partial_{\xi_{i+1}})+\varepsilon_{n-1}(\xi_{n-1}\xi_n\partial_{\xi_n}-\sum_{i = 1}^{n-1}\xi_{n-1}\xi_i\partial_{\xi_i})
+\sum_{i = 1}^{n-1}b_i\xi_n\partial_{\xi_i}+\xi_n\delta
\end{align*}
    where $b_i:=a_{(2, 0, \dots, 0), i}$ and $\delta \in \mathfrak mT_{(bl_{\pa}X), \pa '}$.  
    
    Let us now blow up the point $\pa'$ and consider the $\xi_{n-1} \neq 0$ coordinate chart on which blow up is given by $\xi_{n-1} = \zeta_{n-1}$ and $\xi_i = \zeta_{n-1}\zeta_i$ for $i \in \{1, \dots, n-2, n\}$.  
    We remark that the rank of the linear part of the pull-back of $\nabla$ has perhaps increased at this point.
    Let $\pa''$ be the origin in this new coordinate system.  Again, a direct calculation shows that linear part the pull-back of $\nabla$
    near $\pa''$ can be written as

    \begin{align*}
        (\sum_{i = 1}^{n-3}\varepsilon_i\zeta_i\partial_{\zeta_{i+1}}) + (\sum_{i = 1}^{n-2}b_i\zeta_{n}\partial_{\zeta_i})
    \end{align*}

Let us note that the rank of the linear of the pullback of $\nabla$ at $\pa''$
is strictly less than the rank of the linear part of $\nabla$ at $\pa$ and so the dimension of the $0$-eigenspace of the linear part of $\nabla$ at $\pa''$ is at least $2$ and we may conclude by our induction hypothesis.
\end{proof}

\medskip
\noindent
\emph{Rank $r>1$:}
Assume that the result is proved for $\mbox{rank}(\cF)<r$. By Proposition \ref{th:CharacterizationGeneral} we may assume that $\mathcal F = \Fsing$,
\[
T_{\cF} = \oplus_{i=1}^r \nabla_i \,\cO_{X,\pa},
\]
and that $j^1_{\pa}(\nabla_1)$ is nilpotent. Therefore, by Claim \ref{claim_blow_up_points} there exists a sequence of point blow-ups $\pi_i: (X_i,E_i)\to (X_{i-1},E_{i-1})$ for $i=1\ldots, \ell$, where $\pi_i$ has centre $\pa_{i-1} \in X_i$, $\pa_0 = \pa$ and $(X_0, E_0) = (X,0)$, which extracts a divisor of negative log-discrepancy from $\nabla_1$. Denote by $\pi^{(i)} = \pi_1 \circ \cdots \circ \pi_i$. We may suppose that this sequence is minimal, in which case $\nabla_1^i = \left(\pi^{(i)}\right)^{\ast}(\nabla_1)$ is a well-defined singular vector-field at $\pa_i$, whose linearization is nilpotent and such that $\nabla_1^l$ vanishes along $E_l$ to order $>\epsilon(E_l)$.

Let us first assume that $p_i$ is $\mathcal F_i$ invariant for all $i = 1, \dots, \ell$. Since $\pa_i$ is invariant by $\mathcal{F}_i$, the log-discrepancy must be non-positive; and moreover, if $\pi_i$ extracts a divisor of log discrepancy $<0$ with respect to $\nabla_1$, then it extracts a divisor of log discrepancy $<0$ with respect to $\mathcal F$. In particular, $\pi_\ell$ must extract a divisor of log discrepancy $<0$ and we can conclude.

We may, therefore, assume that there exists $1\leq i_0<\ell$ such that $\pa_{i_0}$ is not $\mathcal F_{i_0}$-invariant.  Let us also assume that $i_0$ is the minimal value such that this holds.  For $i<i_0$, $\pi_i$ extracts a divisor of log discrepancy $\leq 0$.  If for some $i<i_0$, $\pi_i$ extracts a divisor of log discrepancy $<0$, then we may conclude, so we may assume that $\pi_i$ extracts a divisor of log discrepancy $= 0$ for all $i<i_0$.  In particular, $\mathcal F$ is log canonical if and only if $\mathcal F_{i_0}$ is log canonical. Since $\pa_{i_0}$ is not $\mathcal F_{i_0}$ invariant, there must exist a vector field $\partial \in T_{\cF_{i_0}}$ 
such that $\partial$ is non-singular at $\pa_{i_0}$. It is therefore sufficient, by Proposition \ref{th:CharacterizationGeneral}, to prove that $\Fsing_{i_0}$ is not log canonical. Since the rank of this distribution is strictly smaller than $r$, the induction hypothesis implies that we only need to show that there exist a element of $\Fsing_{i_0}$, which has nilpotent linear part and which can be completed into a basis of the distribution. This in turn follows from Lemma \ref{lem:straighteningout} and the fact that $\nabla_1^{i_0}$ has nilpotent linear part at $\pa_{i_0}$.

\subsection{Proof of Theorem \ref{th:CharacterizationSingular}:  $(2) \implies (1)$}

The strategy of the proof is based on the following direct Corollary of \cite{ABTW}.

\begin{lemma}\label{lem:CriteriaF-aligned}
Let $\cC$ be a class of triples such that for any $(X,\cF,E) \in \mathcal C$ and any $\cF$-aligned blow-up $\pi\colon (X',\cF',E') \to (X,\cF,E)$ we have 
\begin{enumerate}
    \item  $(X',\cF',E')\in \cC$; and
    \item the log discrepancy of $\Exc \pi$ is non-negative.
\end{enumerate} 

Then, every $(X,\cF,E)\in \cC$ is a log canonical foliation.
\end{lemma}
\begin{proof}
Let $F$ be a divisor over $X$.  By Zariski's Lemma we may find a finite sequence of blow ups $X_n \to X_{n-1} \to \dots \to X_0 := X$ such that for $i \ge 1$, $p_{i-1}\colon X_i \to X_{i-1}$ is the blow up of $Z_{i-1} := {\rm centre}_{X_{i-1}}(F)$  and such that $X_n \to X$ extracts $F$.  

We proceed by induction on $n$.  

Suppose that $n = 1$. It follows from \cite{ABTW} and the semi-continuity of the resolution invariant presented there that in the neighbourhood of the generic point of $Z_0$, $Z_0$ is an aligned centre.  Since the log discrepancy is unchanged by shrinking $X$ about the generic point of $Z_0$, we may freely replace $X$ by this neighbourhood and so may assume that $X_1 \to X$ is the blow up in an aligned centre and so may conclude immediately. 

Now suppose that $n>1$.  As before, up to shrinking $X$,
we may assume that $X_1 \to X$ is the blow up in an aligned centre and therefore $(X_1, \mathcal F_1, E_1) \in \mathcal C$
where $\mathcal F_1$ is the transform of $\mathcal F_1$ and $E_1$ is the log pull-back of $E$.

 Let us write $K_{\mathcal F_1} = p^*_0K_{\mathcal F}+a B$
where $B$ is the exceptional divisor of $p_0$.
By the $n =1$ case we know that  $a \ge 0$ and  so it follows that $A(F, \mathcal F_1, E_1) \le A(F, \mathcal F, E)$.

We may now apply the induction hypothesis to conclude that $A(F, \mathcal F_1, E_1) \ge 0$ and so $A(F, \mathcal F, E) \ge 0$ as required.
\end{proof}

We will prove that the class $\mathcal C_{{\rm aux}}$ satisfies the conditions of Lemma \ref{lem:CriteriaF-aligned}.

We now study the main properties of $w$-non-negative derivations under a weighted blow-up $\pi: (X',E') \to (X,E)$ of an $E$-adapted weighted centre $\cR$, cf. Section \ref{s_wbu}.
We recall $(X',E')$ is a again logarithmic orbifold since $\cR$ is $E$-adapted.
Let us also remark that for the purposes of Lemma \ref{lem:CriteriaF-aligned} we will only need the Lemma \ref{lem:AuxClosedByFInv-1} in the case that $\pi$ is a standard (un-weighted blow up), however when showing that LCLF foliations form a dominant-thick class we will need to consider the case of weighted blow ups in full generality.

\begin{lemma}\label{lem:AuxClosedByFInv-1}
Let $\pi: (X',E') \to (X,E)$ be the blow-up of an $E$-adapted weighted centre $\cR$. Let $\partial$ be $w$-non-negative singular derivation, and suppose that $j^1_{\pa}(\partial)$ is non-nilpotent. Then, at every point $\pb \in \pi^{-1}(\pa)$ if we let $\sigma\colon U \to X'$ be an orbifold chart at $\pb$, then the derivation $\partial^{\ast}:=\sigma^*\pi^{\ast}(\partial)$ is well-defined and it is either regular, or it is singular with linear part $j^1_{\pb}(\partial^{\ast})$ non-nilpotent.
\end{lemma}

We remark that this Lemma follows easily from McQuillan-Panazzolo's characterisation.  The proof presented here is more computational, but the explicit calculations here will be useful later when we establish that log canonical locally free singularities form a dominant-thick class.

\begin{proof}
We start by setting a general equation for the transform of a derivation by blow-ups of which we will make frequent use. We start by writing
\[
\partial = \sum_{i=1}^r A_i \partial_{x_i} + \sum_{j=1}^{n-r} B_j \partial_{y_j}.
\]
The hypothesis that $\partial$ is $w$-non-negative implies that $\nu_w(A_i) \geq w_i$ and $\nu_w(B_j) \geq 0$. Now, fix a point $\pb\in \pi^{-1}(\pa)$. By re-indexing the coordinate system, and up to replacing $X'$ by an orbifold chart of $\pb$, we may suppose that $\pb$ belongs to the $x_1$-chart
and that the blow up is given by
\begin{equation}\label{eq:ExpressionBUp}
x_1 = u^{w_1}, \quad x_i = u^{w_i}z_i, \quad (i=2,\ldots, r) \quad y_j=y_j, \quad (j=1,\ldots,n-r).
\end{equation}
Let us also denote
\[
C:= \frac{1}{u^{w_1}} \pi^{\ast}(A_1), \quad C_i:= \frac{1}{u^{w_i}} \pi^{\ast}(A_i), \quad (i=2,\ldots, r) \quad D_j = \pi^{\ast}B_j \quad (j=1,\ldots,n-r).
\]
We now get from a direct computation that (in this orbifold chart):
\begin{equation}\label{eq:TransformWeighted0VF}
\partial^{\ast}:=\pi^{\ast}(\partial) = \frac{1}{w_1}C~ u \partial_u + \sum_{i=2}^{r}\left(C_i - \frac{w_i }{w_1}C ~z_i \right) \partial_{z_i} + \sum_{j=1}^{n-r} D_j \partial_{y_j}.
\end{equation}
In particular, since $\partial$ is $w$-non-negative, $\partial^{\ast}$ is a well-defined derivation at $\pb$.

We now turn to the proof that either $\partial$ is regular, or it is singular with non-nilpotent linear part $j^1_{\pb}(\partial^{\ast})$. We divide in two cases:

\medskip
\noindent
\emph{Case I:} Suppose that $\partial$ is $w$-weighted homogenous of degree $0$. This implies that the vector-field $\partial$ is well-defined for all $x\in \mathbb{C}^r$ and $y=0$. Given a point $\pc = (\pc_1, \dots \pc_r, 0, \dots, 0) \in \{y=0\}\setminus \{0\}$ let
\[
\delta_t(\pc) = (t^{w_1}\pc_1,\ldots,t^{w_r}\pc_r,0,\ldots,0)
\]
be the weighted dilation. Note that $\delta_t(\pc)\to 0$ as $t\to 0$. Since $\partial$ is $w$-homogenous of degree $0$, we have
\[
\partial(\delta_t \pc)= d\delta_t \cdot (\partial(\pc)).
\]
Consequently, if $\partial(\pc)=0$, then $\partial(\delta_t \pc)=0$ for all $t\neq 0$. Moreover, differentiating the identity gives
\[
j_{\delta_t \pc}^1(\partial) = d\delta_t\circ j^1_{\pc}(\partial) \circ d\delta_t^{-1}.
\]
Thus $j^1_{\delta_t \pc}\partial$ is conjugate to $j^1_{\pc}\partial$. In particular, having a nilpotent or non-nilpotent linearization is preserved along the $\mathbb C^{\ast}$-orbit of $\pc$. Since nilpotent complex matrices form a closed algebraic set, and the family of matrices $j^1_{\delta_t \pc}\partial$ with $t\in \mathbb C$ is continuos, we conclude that if $j^1_{\pa}\partial$ is non-nilpotent, then $j^1_{\pc} \partial$ is also non-nilpotent.

Let us now re-consider the vector-field $\partial^{\ast}$ and suppose that it is not regular at $\pb$. Note that, if $C(\pb)\neq 0$, then it is clear that $j^1_{\pb}(\partial^{\ast})$ is non-nilpotent. It therefore only remains to consider the case that $C(\pb) = 0$.

Let us consider the auxiliary point $\pc = (1,\pb_2,\ldots,\pb_r,0,\ldots,0)$, and let $\mathfrak{d}:= \pi(\pc)$ (note that $\pi$ is a local biholomorphism around $\pc$, so $\pi^{-1}(\mathfrak{d})=\pc$ also). 

Since $\partial$ is $w$-weighted of degree $0$, we get that $\partial_u(C)=\partial_u(C_i) = \partial_u D_j =0$. In particular, $C(\mathfrak{d})=C(\pb)=0$, $C_i(\mathfrak{d})=C_i(\pb)=0$ and $D_j(\mathfrak{d})=D_j(\pb)=0$. This implies that $\mathfrak{d}$ is a singular point of $\partial^{\ast}$ and, moreover:
\[
j^1_{\pb}(\partial^{\ast}) =
\left(\begin{matrix}
0 & 0\\
0 & M
\end{matrix}\right)
\quad \text{ and } \quad j^1_{\mathfrak{d}}(\partial^{\ast}) = \left(\begin{matrix}
0 & \ast\\
0 & M
\end{matrix}\right)
\]
for some matrix $M$. In particular $j^1_{\pb}(\partial^{\ast})$ is non-nilpotent if, and only if, $j^1_{\mathfrak{d}}(\partial^{\ast})$ is non-nilpotent. Finally, since $\pi$ is a local isomorphism at $\pc$, we conclude that $j^1_{\mathfrak{d}}(\partial^{\ast})$ is non-nilpotent if, and only if, $j^1_{\pc}(\partial)$ is non-nilpotent. We conclude from the first part of the proof. 

\medskip
\noindent
\emph{Case II:} We now consider the general case.  Let us write $\partial = \sum_{k\geq 0} \partial_k$
as a sum of its weighted homogeneous parts. Note that
\[
\pi^{\ast}_{\pb}(\partial) = \sum u^k \widetilde{\partial}_k, \quad \text{ where } \quad \widetilde{\partial}_k\in \cD_{X',\pb}^{\log}.
\]
If $\pb \in \pi^{-1}(\pa)$ is a singular point of $\partial^{\ast}$, this implies that:
\[
j^1_{\pb}(\pi^{\ast}(\partial)) = j^1_{\pb}(\widetilde{\partial}_0) +  j^1_{\pb}(u\widetilde{\partial}_1) 
\]
Now, thanks to the equation \eqref{eq:TransformWeighted0VF}, we see that:
\[
j^1_{\pb}(\widetilde{\partial}_0) =
\left(\begin{matrix}
\lambda & 0\\
0 & M
\end{matrix}\right)
\quad \text{ and } \quad 
j^1_{\pb}(u\widetilde{\partial}_1)  = \left(\begin{matrix}
0 & 0\\
\ast & 0
\end{matrix}\right)
\]
for some $\lambda \in \mathbb{C}$ and matrix $M$. We can conclude easily from Case I. 
\end{proof}

\begin{lemma}\label{lem:AuxClosedByFInv-General}
Let $\pi: (X',E') \to (X,E)$ be the blow-up of the weighted centre $\cR$. Let $\mathcal G$ be a germ of an involutive distribution on $X$ such that $T_{\cG}$ is a locally free $\cO_{X,\pa}$-module generated by $w$-non-negative derivations, equivalently, the weighted centre is $\mathcal G$-invariant. Suppose that $\cG$ satisfies the conditions of Definition \ref{def:Caux} in respect to the coordinates $(x,y)$, that is, it admits a splitting:
\[
\cG = \left(\oplus_{i=1}^{s-e} \partial_i \cdot \cO \right) \bigoplus \left(\oplus_{i=1}^e \partial_{y_i} \cO \right) \quad \text{ $\partial_i(\pa) =0$ and $\partial_i$ $w$-non-negative.}
\]
where $e = \dim T_{\cG}(\pa)$, $\partial_i$ is independent of $(y_j,\partial_{y_j})$ for $j=1,\ldots,e$, and 
\[
{\rm Span}_{\mathbb{C}} \{j^1_{\pa}(\partial_1),\ldots,j^1_{\pa}(\partial_{s-e}) \},
\]
contains no non-zero nilpotent element and has dimension $s-e$.

Then, 
\begin{enumerate}
    \item at every point $\pb \in \pi^{-1}(\pa)$, if $\sigma\colon U \to X'$ is an orbifold chart at $\pb$ the pull-back distribution $\cG':=\sigma^{-1}\pi^{-1}(\cG)$ is well-defined, locally free, and it satisfies the conditions of Definition \ref{def:Caux}; and 
    \item $\pi$ extracts a divisor of log discrepancy $\ge 0$.
\end{enumerate}

\end{lemma}
\begin{proof}
We will first prove (1) and (2) under the additional hypothesis that $e=0$, i.e., $\Freg = 0$.

We first prove (1), so fix $\pb\in \pi^{-1}(\pa)$. 
It follows from Lemma \ref{lem:AuxClosedByFInv-1} that $\cG'$ is well-defined and locally-free and 
generated by $\partial'_1:= \pi^*\partial_1, \dots, \partial'_s:= \pi^*\partial_{s}$.

Denote by $f:= \dim_{\mathbb C} T_{\cG'}(\pb)$. If $f=0$, the result is immediate from Lemma \ref{lem:AuxClosedByFInv-1} applied to every derivation $\partial_{\lambda} = \sum_{i=1}^s \lambda_i \partial_i$, for $\lambda \in \mathbb{C}^s\setminus \{0\}$. So, let us suppose that $f>0$, and we will handle this case by
constructing a splitting of $\mathcal G'$ near $\pb$.

We claim that $[\partial_i',\partial_j'](\pb)=0$ for all $i$ and $j$. In fact, from the fact that $\cG$ is involutive, we have that:
\[
[\partial_i,\partial_j] = \sum_{k=1}^{s} f_{ijk} \partial_k, \quad f_{ijk}\in \cO_{X,\pa}.
\]
By assumption, $j^1_{\pa}(\partial_1), \ldots, j^1_{\pa}(\partial_s)$ generates an abelian Lie algebra, and so
\[
0=[j^1_{\pa}(\partial_i),j^1_{\pa}(\partial_j)] = j^1_{\pa}([\partial_i,\partial_j])  = \sum_{k=1}^{s} f_{ijk}(\pa) j^1_{\pa}(\partial_k)
\]
which implies that that $f_{ijk}(\pa) =0$ for all $k$.  We easily conclude that $[\partial_i',\partial_j'](\pb)=0$ for all $i$ and $j$, as claimed.

Next, up to relabelling, we may assume that 
\[
\dim \mbox{Span}_{\mathbb{C}}\{\partial_{s-f+1}'(\pb), \ldots, \partial_s'(\pb)\} = f.
\]
By the Rectification Theorem (cf. \cite[Theorem 1.18]{MR2363178}), there exists coordinates $(v,w)$ at $\pb$, such that
\[
\partial_{v_i} \in T_{\cG', \pb} \quad \text{ and } \quad \pi^{\ast}\partial_{s-f+i} = \partial_{v_i} + o(v,w), \quad i=1,\ldots,  f
\]
In particular, note that
\[
T_{\cG', \pb} = \mbox{Span}_{\cO_{X',\pb}}\{\partial_{v_1},\ldots, \partial_{v_f}, \pi^{\ast}(\partial_1),\ldots,\pi^{\ast}(\partial_{s-f})\}.
\]
Next, for any $1 \leq i \leq s-f$, we may find $a_{ij} \in \mathbb C$ such that $\pi^*\partial_i - \sum_{j = s-f+1}^s a_{ij}\pi^*\partial_j$ vanishes at $\pb$.
We may freely replace $\partial_i$ by $\partial_i -\sum_{j = s-f+1}^s a_{ij}\partial_j$ and therefore we may
assume that $\pi^*\partial_1, \dots, \pi^*\partial_{s-f}$ all vanish at $\pb$.

Now, consider the vector-field
\[
\partial_{\lambda} = \sum_{i=1}^{s-f} \lambda_{i}\partial_i, \quad \lambda \in \mathbb{C}^{s-f}\setminus \{0\}
\]
is singular and has non-nilpotent linear part $j^1_{\pa}(\partial_{\lambda})$. By Lemma \ref{lem:AuxClosedByFInv-1}, it's pull-back $\partial_{\lambda}' = \pi^{\ast}(\partial_{\lambda})$ also has non-nilpotent linear part $j^1_{\pb}(\partial_{\lambda}')$. Moreover, we have that
\[
[\partial_{v_i}, \partial_{\lambda}'](\pb) = [\pi^{\ast}(\partial_{s-f+i}), \partial_{\lambda}'](\pb) =0 \implies  [\partial_{v_i}, j^1_{\pb}(\partial_{\lambda}')] \equiv 0
\]
Now, consider
\[
\tilde \partial_{\lambda} :=\partial_{\lambda}'- \sum_{i=1}^f \partial_{\lambda}'(v_i) \partial_{v_i}.
\]
Since $[\partial_{v_i},j^1_{\pb}\partial_{\lambda}'] \equiv 0$ (here we are abusing notation slightly by considering $j^1_{\pb}\partial_{\lambda}'$ as a linear vector field)  for $i=1,\ldots,f$, we conclude that $j^1_{\pb}(\tilde \partial_{\lambda})$ is independent of $(v_i,\partial_{v_i})$ for all $i=1,\ldots,f$. Moreover, for the same reason:
\[
j^1_{\pb}(\partial_{\lambda}') = 
\left(\begin{matrix}
0 & \ast\\
0 & M
\end{matrix}\right) \quad \text{ and, therefore, } j^1_{\pb}(\tilde \partial_{\lambda}) = 
\left(\begin{matrix}
0 & 0\\
0 & M
\end{matrix}\right)
\]
which implies that $ j^1_{\pb}(\tilde \partial_{\lambda})$ is non-nilpotent if, and only if, $j^1_{\pb}(\partial_{\lambda}')$ was non-nilpotent. We can conclude easily.

(2) now can easily be deduced from Lemma \ref{lem: codim1 zeros of lclf}.  Indeed
let $E$ be the exceptional divisor of the blow up $\pi$.  The log discrepancy of $E$ is precisely is precisely the order of vanishing of $\pi^*(\partial_1 \wedge \dots \wedge \partial_r)$ at the generic point of $E$ when
considered as a section of $\bigwedge^rT_X(-\log E)$.
Lemma \ref{lem: codim1 zeros of lclf} guarantees that this order of vanishing is $=0$ and we may conclude.

\medskip

Finally, we now suppose that $e>0$.  (1) and (2) follow directly from the above case, by arguing via a transverse slice to the regular directions,  combined with the observation that $\pi^{\ast}(\partial_{y_i}) = \partial_{y_i}$ in the expression of the blow-up \eqref{eq:ExpressionBUp}.
\end{proof}

\begin{lemma}\label{lem:SolvableCommutative}
Let $L \subset B(V)$ be a $r$-dimensional sub-vector-space, closed by Lie brackets and commutative. Then, there exists a basis $\{A_1, \ldots, A_r\}$ of $L$, and a decomposition
\[\
V = V_1 \oplus V_2 \oplus \ldots \oplus V_s,
\] with $r\leq s\leq n =\dim V$, such that:
\begin{itemize}
\item[(i)] For all $i$ and $j$, $V_j$ is invariant by the linear mapping associated to $A_{i}$;
\item[(ii)] For all $i$ and $j$, the restricted mapping $A_{i|V_j}$ admits an unique eigenvalue $\lambda_{ij} \in \mathbb{C}$;
\end{itemize}
If, moreover, there are no non-zero nilpotent matrices in $L$, then:
\begin{itemize}
\item[(iii)] For every $i$, $\lambda_{ii} = 1$ and $\lambda_{ij}=0$ for all $j\leq r$ such that $i\neq j$.
\end{itemize}
\end{lemma}
\begin{proof}
We start by showing condition $(i)$ and $(ii)$ by induction on the dimension $n$ of $V$; note that if $n=1$, the result is trivial, and suppose that the result is proved whenever $n'<n$. Consider an arbitrary set of generators $\{B_1,\ldots, B_r\}$ of $L$. Note that, if all matrices have a unique eigenvalue, then condition $1$ is satisfied with $V_1 = V$. So, suppose that at least one of the matrices, say $B_1$ admits two distinct eigenvalues. Let $W_1, \ldots, W_t$ be the arbitrary generalized eigenspaces of $B_1$, each of them associated to a different eigenvalue $\lambda_i$. By the Jordan decomposition of $B_1$, there exists $k \in \mathbb{N}$ such that:
\[
v\in W_i \, \iff \, (B_1 - \lambda_i \, Id )^k (v) =0
\]
Since every other matrix $B_j$ commutes with $B_1$, we conclude that:
\[
(B_1 - \lambda_i \, Id )^k B_j(v) = B_j (B_1 - \lambda_i \, Id )^k (v)
\]
implying that $W_i$ is invariant by $B_j$ for every $i$ and $j$. We conclude that (i) and (ii) holds by induction applied to the restriction $\{B_{1|W_j}, \ldots,B_{r|W_j} \}$ for every $j$. 

In order to prove $(iii)$, denote by $\lambda_{i} = (\lambda_{i1},\ldots, \lambda_{is})$ the associated eigenvalues (with possible repetitions) of $B_i$. As the $B_i$'s form a basis of $L$, and there are no non-zero nilpotent matrix in $L$, the vectors $\{\lambda_1,\ldots, \lambda_r\}$ must be $\mathbb{C}$-linearly independent. Apart from reordering the invariant vector-spaces $V_i$, we may suppose that $\overline{\lambda}_i= (\lambda_{i1},\ldots, \lambda_{ir})$ are $\mathbb{C}$-linearly independent. Therefore, there exists a linear change of generators $\{A_1,\ldots, A_r\}$, such that $\lambda_{ii}=1$ and $\lambda_{ij}=0$ for all $j\leq r$ such that $i\neq j$, as needed.
\end{proof}

\begin{lemma}
\label{lem: codim1 zeros of lclf}
Let $(X, \mathcal F, E) \in \mathcal C_{\rm aux}$
and suppose that $T_{\mathcal F}$ be generated by $\partial_1, \dots, \partial_r$.

Then $\eta:=\partial_1\wedge \dots \wedge \partial_r \in \bigwedge^r T_X(-\log E)$ does not vanish at the generic point of $E$. 
\end{lemma}
\begin{proof}
The lemma can be verified at a general point of $E$, so we may freely assume that $E$ is smooth and irreducible, and we may replace $X$ by a neighbourhood of a general point of $E$ whenever necessary.

We first claim that for a general point $\pb \in E$ we have that $\rk T_{\mathcal F}(\pb) \ge \rk \mathcal F -1$, i.e., $\rk \Fsing_\pb \le 1$.
So, fix a point $\pa \in E$.
Let $\mathfrak F_{\mathfrak a}$ denote the Lie algebra generated by $j^1_{\pa}(\partial_1), \dots, j^1_{\pa}(\partial_r)$.
Since $\mathfrak F_{\mathfrak a}$ is an abelian Lie algebra, by Lemma \ref{lem:SolvableCommutative}, possibly replacing $\partial_1, \dots, \partial_r$ by a different set of generators, we may find a system of coordinates $x_1, \dots, x_n$ such that 
\[\partial_i(x_j) = \lambda_{ij} x_j \mod \mathfrak m_{\mathfrak a}^2\]
where $\lambda_{ii} \in \mathbb C^*$
and $\lambda_{ij} = 0$ for $i \neq j$.
So, we may extend $x_1, \dots, x_r$ to a system of coordinates and with respect to this system of coordinates we have
\[\partial_i = \lambda_{ii}x_i\partial_{x_i}+\sum_{j = r+1}^na_{ij}x_j\partial_{x_j}+\tilde \partial_i\]
where $\tilde \partial_i \in \mathfrak m^2T_{X, \pa}$.

Up to relabelling we may assume that $y \mod \mathfrak m_{\pa}^2$ is not contained in the span of $x_2, \dots, x_r \mod \mathfrak m_\pa^2$, and hence $(x_2, \dots, x_r)$ give a system of coordinates on $E$ at all points $\pb$
 in some sufficiently small neighbourhood of $\pa$.  Choosing a point $\pb$ in this neighbourhood where $x_2 \neq 0, \dots, x_r \neq 0$ therefore gives a point as claimed.

To prove the Lemma it suffices to consider a small neighbourhood of a general point $\pb \in E$, so by our previous paragraph we may freely assume that $\rk \Fsing_\pb = 1$.  We may therefore find coordinates $(x_1, \dots, x_n)$ on $X$ such that $E = \{x_1 = 0\}$ and $\mathcal F$ is generated by $\partial, \partial_{x_2}, \dots, \partial_{x_r}$ where $\partial_{x_2}, \dots, \partial_{x_r}$ generate $\Freg_\pb$ and $\partial$ generates $\Fsing_\pb$.

If $\partial$ is non-singular at a general point of $E$, then $\mathcal F$ is non-singular at a general point of $E$ and our Lemma follows immediately.  If $\partial$ is singular at a general point of $E$, then since the linear part of $\partial$ at $\pb$ is non-nilpotent by assumption it follows that (up to recaling $\partial$ by a unit) we may write $\partial = x_1(\partial_{x_1}+\sum_{i = 2}^n a_i\partial_{x_i})$
where $a_i \in \mathcal O_{X, \pb}$.
In this case it is easy to verify that $E$ is not invariant by $\mathcal F^{\rm sat}$ and that $x_1^2\not\mid \eta$.
\end{proof}

We are finally ready to prove:

\begin{proof}[{Proof of Theorem \ref{th:CharacterizationSingular}:  $(2) \implies (1)$}]
It is enough to show that $\cC_{\mathrm{aux}}$ satisfies the hypotheses of Lemma \ref{lem:CriteriaF-aligned}. Fix a triple $(X,\cF,E)$, an $\cF$-aligned centre $\cA_J$, a point $\pa$ in its support and let $\pi\colon X' \to X$ be the (weighted) blow up in $\cA_J$. By the definition of $\cF$-aligned centre, cf. \cite[Definition 4.4.1]{ABTW}, there exists a coordinate system $(x,y,z)$ such that:
\[
\cA_{J} \cdot \cO_{X,\pa} = \cO_{X,\pa}[t^{1/a_i}x_i,t^{1/b_j}y_j,t^{1/c_k}z_k ]^{{\rm int}}_{l,r,s}
\]
and a presentation 
\[
T_{\cF, \pa} = \mbox{span}\left(\partial_{x_1},\ldots, \partial_{x_l}, \eta_1,\ldots, \eta_m\right)
\]
where the derivations $\eta_j$ are independent of $(x_i,\partial_{x_i}) $ and the Rees algebra 
\[
\cA_{K} := \cO_{X,\pa}[t^{1/b_j}y_j,t^{1/c_k}z_k ]^{{\rm int}}_{r,s}
\]
is $\cF_{\pa}$ invariant.  In what follows, we won't distinguish between the coordinates $(y,z)$ and we will write only in terms of $y$; the distinction does not intervene in the proof below. We divide the proof in two cases:

\medskip
\noindent
\emph{Case I: $\cF$-invariant centre}. In this case, note that $l = 0$ and hence 
\[
T_{\cF, \pa} = \langle \eta_1,\ldots,\eta_m\rangle 
\]
where $m = \mbox{rank}(\cF)$, since $T_{\cF, \pa}$ is free. Consider now an splitting of $\cF_{\pa}$, that is:
\[
\cF_{\pa} = \Freg \oplus \Fsing
\]
in respect to coordinate systems $(u,v)$, that is:
\[
\Freg = \oplus \partial_{u_i} \cO_{X,\pa}, \quad \Fsing = \oplus \nabla_j \cO_{X,\pa}
\]
where $\nabla_j$ are independent of $(u_i,\partial_{u_i})$. It now follows from (the proof of) \cite[Lemma 7.2.7]{ABTW}, that the centre $\cA_J$ admits a presentation adapted to this coordinate system, that is, we may suppose that:
\[
\cA_J = \cO_{X,\pa}[t^{1/b_1}v_1,\ldots, t^{1/b_r}v_r ]^{{\rm int}}.
\]
We conclude easily from Lemma \ref{lem:AuxClosedByFInv-General}.

\medskip
\noindent
\emph{Case II: $\cF$-aligned centre}. We argue by induction on $l$, the case $l=0$ corresponding to Case I.  So suppose that $l > 0$.

Let $\pb \in \pi^{-1}(\pa)$ be a point. Note that $\pb$ belongs to either an $x_i$-coordinate chart or a $y_j$-coordinate chart for some $1 \leq i \leq l, 1 \leq j \leq r$.  Up to relabelling we may freely assume that $\pb$ belongs to either the $x_1$-coordinate chart or the $y_1$-coordinate chart.

Suppose that $\pb$ belongs to the $x_1$-chart and consider the auxiliary distribution $\mathcal F_1$ defined by
\[
T_{\cF_1}:= \langle x_1\partial_{x_1}, \partial_{x_2}, \ldots\partial_{x_l}, \eta_1,\ldots, \eta_m\rangle.
\]
It follows from a direct computation in the $x_1$-chart, that the strict transforms of $\cF$ and of $\cF_1$ coincide everywhere on the pre-image of $\pa$; we conclude, by induction, that the log-discrepancy is non-negative and that $T_{\cF', \pb}$ admits a presentations which satisfies the conditions of Definition \ref{def:Caux}.

Suppose that $\pb$ belong to the $y_1$-coordinate chart where $\pi$ is given by
\[
y_1 = u^{\beta}, \quad y_j = u^{\beta_j}\tilde{y}_j, \quad x_i = u^{\alpha_i} \tilde{x}_i.
\]
It follows from a direct computation that:
\[
T_{\cF', \pb} = \langle \partial_{\tilde{x}_1},\ldots, \partial_{\tilde{x}_l}, \pi^{\ast}_{\pb}(\eta_1), \ldots, \pi^{\ast}_{\pb}(\eta_m) \rangle
\]
Moreover, as $\eta_i$ are all independent of $(x_i,\partial_{x_i})$, we have that:
\[
\nabla_j '= \pi^{\ast}(\eta_j) - \sum_{i=1}^l \pi^{\ast}(\eta_j)(x_i)\partial_{x_i}
\]
are all independent of $(\tilde x_i,\partial_{\tilde x_i})$. Moreover, $\nabla'_i$ has the same expression of the pull-back of $\eta_i$ by the blowing-up with the $\cF$-invariant centre $\cA_K$. We may then conclude from Case I.
\end{proof}

\section{Thick and dominant-thick classes}

\subsection{Dominant-thick reduction of singularities}

We start with a slightly more restrictive notion of a \emph{thick} class of singularities, following \cite{ABTW}:

\begin{definition}\label{def:AlmostThick}
We say that a class $\cC$ of foliated logarithmic orbifolds $(\underline X, \underline \cF, \underline E)$ is \emph{dominant-thick} if 
\begin{enumerate} 
\item\label{defItem:AlmostthickProduct} If $(\underline B,\underline \cG,\underline E) \in \cC$ and $(\underline X,  E_{\underline X})$ is a log smooth orbifolds, then the product foliated orbifold $(\underline Y,\underline \cH, E_{\underline Y})$ given by
\[
\underline Y= \underline X \times \underline B, \quad 
\underline \cH =   \pi_{\underline X}^*T_{\underline X}(-\log  E_{\underline X})\oplus \pi_{\underline B}^* \underline \cG, \quad  E_{\underline Y} = \pi_{\underline X}^{-1}(E_{\underline X}) +\pi_{\underline B}^{-1}(\underline E)
\]
 belongs to $\cC$;
\item\label{defItem:AlmostthickFaligned} If  $(\underline Y,\underline \cF, \underline E) \in \cC$ and  $\phi: (\underline Y',\underline \cF',\underline E') \to (\underline Y,\underline \cF,\underline E)$ is an $\underline \cF$-aligned blowup then $(\underline Y',\underline \cF',\underline E') \in \cC$; and
\item\label{defItem:AlmostthickRestriction} If  $(\underline Y,\underline \cF,\underline E) \in \cC$ and $\underline X\subset \underline Y$ is an $\underline \cF$-transverse centre such that $\underline X$ is not contained the orbifold locus of $\underline Y$ then $(\underline X, \underline \cF_{\underline X}, E_{\underline X}) \in \cC$, where $\underline \cF_X = \underline{\cF}_{ \boldsymbol | \boldsymbol | \underline X}$ is the saturated restriction, see \cite[Definition A.1.4(2)]{ABTW}, and $E_{\underline X} = E_{|\underline{X}}$.
\end{enumerate}
\end{definition}

\begin{remark}
Every thick class $\cC$ is also dominant-thick.
\end{remark}

Moreover, we can easily modify the proof of \cite[Theorem 1.3.3]{ABTW} to obtain the following:

\begin{theorem}[Dominant-thick Reduction of singularities]\label{thm:ResSubsClasses}
Let $\cC$ be a dominant-thick class. Let $(\underline B,\underline \cG,\underline E_{\underline B}) \in \cC$ and consider a rational (or meromorphic) dominant morphism $\phi: (\underline X,\underline E)\dashrightarrow (\underline B,\underline E_{\underline B})$ whose graph projects properly over $\underline X$. 

Consider the triple $(\underline X, \underline{\cF},\underline E)$, where $\underline{\mathcal{F}} = \phi^{\ast}_{\rm sat}(\underline{\cG})$ is the saturated pullback of 
$\underline \cG$ by $\phi$, see \cite[Definition A.1.4]{ABTW}. There exists a proper birational or bimeromorphic morphism 
$\tau: (\underline X',\underline \cF',\underline E') \to (\underline X,\underline \cF,\underline E)$, where $\underline \cF'$ is the strict transform of 
$\underline \cF$, such that $(\underline X',\underline \cF',\underline E') \in \cC$.
 
The process is functorial for field extensions and smooth morphisms with respect to the pair $(\underline \cF,\phi)$.
\end{theorem}
\begin{proof}
    See Appendeix \ref{app:ResSubsClasses}.
\end{proof}

\subsection{Dominant-thick classes: Orbifold LCLF}

\begin{definition}
    \label{def:lclf}
    We say that an involutive distribution $\mathcal F$ on a variety $X$ is log canonical and locally free (LCLF) provided
    \begin{itemize}
        \item $T_{\mathcal F}$ is locally free; and 
        \item $\mathcal F$ is log canonical.
    \end{itemize}
\end{definition}

\begin{theorem}
\label{thm_lclf_are_dominant-thick}
    Orbifold LCLF foliations form a dominant-thick class.
\end{theorem}
\begin{proof}
    This essentially follows from the proof of Theorem \ref{th:CharacterizationSingular}.
\end{proof}

The following Lemma shows that the coarse moduli of a foliation which is orbifold LCLF is log canonical.  Note, however, that the foliation on the coarse moduli space will in general not be locally free.

\begin{lemma}\label{lem:LCLFOrbifold}
Let $\mathcal C$ be the class of log canonical locally free foliations, and consider $(\underline X, \underline{\mathcal F}, \underline E) \in \mathcal C^{{\rm orb}}$ and let $(X, \mathcal F, E)$ be its coarse moduli.  Then, $\mathcal F$ is a log canonical foliation.
\end{lemma}
\begin{proof}
This follows immediately from Lemma \ref{lem_RH}.(2).
\end{proof}

\subsection{Orbifold pre-simple singularities}

\subsubsection{Definition of pre-simple singularities}
Let $(X,\cF,E)$ be a logarithmic complex analytic manifold, and suppose that $T_{\mathcal{F}} \subset T_X(-\log E)$ be a corank $1$ saturated subsheaf. In this case, $\mathcal{F}^{\perp}$ is a vector-bundle, which implies that for every point $\pa \in X$, the stalk $\mathcal{F}^{\perp}_{\pa}$ is generated by a one-form $\omega \in \Omega^1_{\pa}(\log E)$. Moreover, there exists Euclidean $E$-adapted coordinates $(v,z) = (v_1,\ldots,v_{n-e},z_1,\ldots,z_e)$ centered at $\pa$ such that:
\begin{equation}\label{eq:NormalForm1form}
\omega  = \sum_{i=1}^e A_i(v,z) \frac{dz_i}{z_i} + \sum_{j=1}^{n-e} B_j(v,z) dv_j
\end{equation}
where $A_i,\, B_j \in \mathcal{O}_{X,\pa}$ , $E= (\prod z_i =0)$ and $\omega$ is integrable, that is:
\[
\omega \wedge d\omega \equiv 0.
\]
We may now define pre-simple singularities.

\begin{definition}[{\cite[Def. 3]{C}, see also \cite[Def. 4]{D2015}}] A point $\pa \in X$ is said to be a \emph{pre-simple} point of $(X,\mathcal{F},E)$ if one of the following conditions is satisfied:
\begin{itemize}
\item[I)] The ideal of coefficients $(A_1,\ldots,A_e,B_1,\ldots,B_{n-e})  = \mathcal{O}_{X,\pa}$;
\item[II)] There exists $i_0 \in \{1,\ldots,e\}$ such that the linear part of $A_{i_0}$ at $\pa$ depends on the coordinates $v$, that is $L_{\pa}(A_{i_0})_{|\{z_1 = \dots = z_e=0\}} \neq 0$.
\end{itemize}
We say that $(X,\cF,E)$ is pre-simple of type (I) if it satisfies condition (I);

\noindent
We say that $(X,\cF,E)$ is pre-simple of type (II) if it satisfies condition (II), but \emph{not} (I);

\noindent
We say that $(X,\cF,E)$ is pre-simple if it is pre-simple at every point $\pa \in X$.
\end{definition}

Our goal is to prove that pre-simple singularities form \emph{dominant-thick class}. We postpone the discussion of \emph{simple} singularities to section \ref{ssec:ReductionToSimple}.

Before specializing our study to pre-simple singularities, nevertheless, recall the following useful invariant:

\begin{definition}[see {\cite[page 919]{C}}]\label{def:dimensionalType}
The dimensional type of $\cF$ at a point $\pa$ is:
\[
\tau(\cF,\pa):= \mbox{dim}_{\mathbb{C}} T_X(\pa)/ T_{\cF}(\pa).
\]
\end{definition}

The dimensional type has the following consequence for the normal form \eqref{eq:NormalForm1form}:

\begin{lemma}\label{lem:NFdimensionalType}
Let $\tau(\cF,\pa)$ be the dimensional type of $\cF$ at $\pa$. Then, there exists Euclidean $E$-adapted coordinates 
\[
(x,v,z) = (x_1,\ldots,x_{n-\tau}, v_1,\ldots,v_{\tau-e},z_1,\ldots,z_e)
\]
centered at $\pa$ such that:
\begin{equation} 
\omega  = \sum_{i=1}^e A_i(v,z) \frac{dz_i}{z_i} + \sum_{j=1}^{\tau-e} B_j(v,z) dv_j
\end{equation}
where $A_i,\, B_j \in \mathcal{O}_{X,\pa}$ , $E= (\prod z_i =0)$, and $\omega$ is a generator of $\cF^{\perp}_{\pa}$.
\end{lemma}
\begin{proof}
This is a direct consequence of the rectification theorem of vector fields.
\end{proof}

\subsubsection{Properties of pre-simple singularities}

Note that a pre-simple foliation of type (I) is, in fact, log-smooth:

\begin{lemma}\label{lem:PreSimpleLogSmooth}
Let $(X,\cF,E)$ be a co-rank $1$ foliated logarithmic variety and $\pa\in X$. The following are equivalent:
\begin{enumerate}
\item $(X,\cF,E)$ is pre-simple of type (I) at $\pa$;
\item $(X,\cF,E)$ is log-smooth at $\pa$;
\item $(X,\cF,E)$ is formally log-smooth at $\pa$.
\end{enumerate}
\end{lemma}
\begin{proof}
The equivalence between $(2)$ and $(3)$ are immediately from faithful flatness of $\cO_{X,\pa} \to \widehat{\cO}_{X,\pa}$. We only need to prove that $(1)$ is equivalent to $(2)$.

Suppose that $(X,\cF,E)$ is pre-simple. First, assume that $(A_1,\ldots,A_e) = \mathcal{O}_{X,\pa}$ (the case that $(B_1,\ldots,B_{n-e}) = \mathcal{O}_{X,\pa}$ is analogous). Without loss of generality, we may suppose that $A_1 =1$. Note that $\cF$ is generated by:
\[
\partial_i := A_i z_1 \partial_{z_1} - z_i\partial_{z_i}, i=2,\ldots,e; \quad \nabla_j := B_j z_1 \partial_{z_1} - \partial_{v_j}, \,j=1,\ldots,n-e
\]
and we conclude from \cite[Lemma 7.1.2]{ABTW}.

Next, suppose that $\cF$ is log-smooth at $\pa$. Then $\cF$ is pre-simple by combining \cite[Lemma 7.1.2]{ABTW} and Gaussian elimination. 
\end{proof}

Recall that log-smooth foliations form a thick class, as shown in \cite{ABTW}, and thus satisfy several useful birational properties. Our goal is to extend, as much as possible, these properties to pre-simple singularities. From now on, therefore, we focus on the study of pre-simple singularities of type (II). We start with a warning:

\begin{warning}
Some of the very basic properties of pre-simple singularities of type (II) demand non-trivial foliation theory to be proven. For instance, consider a possible extension of the notion of pre-simple singularities to non-integrable $1$-forms; in this case, the property of being pre-simple would \emph{not} be open. To see this, consider the non-integrable form
\[
\eta = v\frac{dz_1}{z_1} + z_2^2 \frac{dz_2}{z_2} + v^2 dv
\]
which satisfies condition (II) of pre-simple singularities at the origin, but not at any other point of the curve $\Gamma = (z_2=v=0)$.

Not withstanding this difficulty, by combining the definition of pre-simple singularities with geometrical arguments and a careful inspection of the integrability condition, Cano proves that:

\begin{proposition}[{\cite[Proposition 14]{C}}]
The set of non pre-simple singularities:
\[
\Sing^{\ast}(X,\cF,E) := \{\pa\in  X:\, \pa \text{ is not a pre-simple singularity of }(X,\cF,E)\} 
\]
is a closed analytic subset of $X$. In particular, being pre-simple is an analytic-Zariski open condition.
\end{proposition}
\end{warning}

For our purposes, it will be useful to have a formal normal form presentation of pre-simple singularities of type (II). We recall in here the formal normal form obtained by Cano, via simultaneous Jordanization techniques:

\begin{lemma}[{\cite[Lemma 5 and Proposition 46]{C}}]\label{lem:NFPresimpleII}
Let $(X,\cF,E)$ be a foliated logarithmic variety where $\cF$ is a co-rank one foliation. Fix a point $\pa \in X$.
\begin{enumerate}
\item Suppose that $(X,\cF,E)$ is pre-simple of type (II) at $\pa$. Then, there exists formal $E$-adapted coordinates 
\[
(x,y,z) = (x_1,\ldots,x_{n-e-1},y,z_1,\ldots,z_e),
\]
where $(x,z) \in \cO_{X,\pa}$ and $y \in \widehat{\cO}_{X,\pa}$, and a generator $\omega$ of $\cF^{\perp}_{\pa} $ admitting presentation:   
\begin{align}
\label{eq_formal_presentation}
\omega = u(x,y,z)\cdot y \cdot \left( \sum_{i=1}^e C_i(y,z) \frac{dz_i}{z_i} + B(y,z) \frac{dy}{y} \right),
\end{align}
where the formal ideal $(C_1, \ldots,C_e,B)=\widehat{\cO}_{X,\pa}$ and $u(\pa)\neq 0$. 

\item Conversely, suppose that there exists formal $E$-adapated coordinates \[(x_1, \dots, x_{n-e-1}, y, z_1, \dots, z_e)\] such that $\mathcal F$ is generated by a $1$-form with a formal presentation at a point $\pa \in X$ as in \eqref{eq_formal_presentation} where the formal ideal $(C_1, \ldots,C_e,B)=\widehat{\cO}_{X,\pa}$ and $u(\pa)\neq 0$.  Then $(X, \mathcal F, E)$ is pre-simple at $\pa$.
\end{enumerate}
\end{lemma}

\begin{remark}\label{RK:BasicPreSimpleII}\hfill
\begin{enumerate}
\item The formal normal form from Lemma \ref{lem:NFPresimpleII} allows us to conclude that, if we add a formal divisor $H = (y=0)$ to $E$, say $D = E \cup H$, and saturate $\widehat{\cF}_{\pa}$ in respect to $D$, say $\widehat{\cG}_{\pa}$, then $(\widehat{\cG}_{\pa},D)$ is formally a log-smooth foliation. This observation helps one to anticipate why the class of pre-simple singularities are expected to be closed by $\cF$-aligned blow-ups. In subsection \ref{ssec:FormalCharacterizationPresimple} below, we will establish a version of the converse statement.

\item The tangent sheaf of a foliation with pre-simple singularities is locally free. Indeed: this is true for log-smooth foliations, so it is also true for pre-simple type (I); and this is \emph{formally} true for pre-simple type (II) foliations by Lemma \ref{lem:NFPresimpleII}, so equally for $\cF$, by faithful flatness.
\end{enumerate}
\end{remark}

We are now interested in establishing a version of Lemma \ref{lem:NFPresimpleII} which would be \emph{compatible} with the presentation of an $\cF$-aligned centers, just as we have previously done for monomial foliations \cite[Lemma 7.2.7]{ABTW}:

\begin{proposition}\label{prop:NormalFormAlligned}
Let $(X,\cF,E)$ be a foliated logarithmic variety where $\cF$ is a co-rank $1$ foliation. Let $\cA_J$ be an $\cF$-aligned center and fix a point $\pa \in V(\cA_J)$ where $\cF$ is pre-simple of type (II). Then, there exists formal $E$-adapted coordinates 
\[
(x,y,z) = (x_1,\ldots,x_{n-e-1},y,z_1,\ldots,z_e),
\]
where $(x,z) \in \cO_{X,\pa}$ and $y \in \widehat{\cO}_{X,\pa}$ such that:
\begin{itemize}
\item The center $\cA_J$ satisfies one of the following normal forms:
\[
\begin{aligned}
 \cA_J &=  \widehat{\cO}_{X,\pa} [ x_it^{1/a_i}, y t^{1/b}, z_k t^{1/c_k}]_{l,1,s}\\
\text{ or } \cA_J &=   \widehat{\cO}_{X,\pa} [ x_it^{1/a_i}, z_k t^{1/c_k}]_{l,0,s}
\end{aligned}
\]
\item The sheaf $\cF^{\perp} \subset \Omega^1_{X}(\log E)$ is generated at $\pa$ by a $1$-form $\omega \in \Omega^1_{X,\pa}(\log E)$ admitting a formal presentation:   
\[
\omega = u(x,y,z) \, y\left( \sum_{i=1}^e C_i(y,z) \frac{dz_i}{z_i} + B(y,z) \frac{dy}{y} \right)\quad \in \cF^{\perp} \cdot \widehat{\cO}_{X,\pa},
\]
where the formal ideal $(C_1,\ldots, C_e,B)=\widehat{\cO}_{X,\pa}$ and $u(\pa) \neq 0$.
\end{itemize}
\end{proposition}
\begin{proof}
Fix a generator $\omega$ of $N^*_{\mathcal F}$ near $\pa$. We argue by induction on the number of transverse variables in the $\cF$-aligned center. More precisely, consider an Euclidean $\cF$-aligned presentation:
\[
\begin{aligned}
\cA_{J} &= \cO_{X,\pa}[x_it^{1/a_i},y_jt^{1/b_j}, z_kt^{1/c_k}]_{l,r,s}.
\end{aligned}
\]
We argue by induction on $l$. The base case, given by $l=0$, corresponds to:

\smallskip
\noindent
\emph{Case I:} Suppose that $\cA_J$ is an $\cF$-invariant center; in particular, there are no $x$-variables. We start by showing that $r$, the number of $y$-coordinates, must be $\leq 1$.

Indeed, by combining \cite[Prop. 2]{D2015} and \cite[Lemma 5]{C}, the hypothesis that $\omega$ is pre-simple of type (II) implies that $\tau(\cF,\pa) = e+1$ (where we recall that $e$ is the number of irreducible components of $E$ at $\pa$). We will now chose coordinates, such as in Lemma \ref{lem:NFdimensionalType}, but we will be careful in order to preserve the $\cF$-aligned presentation of the centre. Indeed, note that $T_{\cF}(\pa)$ is a linear subspace of dimension $m:=n-(e+1)$, which implies that there exists $\partial_1,\ldots, \partial_m$ regular derivations in $\cF_{\pa}$ which are linearly independent. By the Rectification Theorem, \cite[Theorem 1.18]{MR2363178}, we may suppose without loss of generality that they generate a regular foliation $\cG \subset \cF$ of rank $m$. By Frobenious Theorem, moreover, there exists coordinates $(v_1,\ldots,v_m,w,z)$ such that $\cG = \mbox{Span}\{\partial_{v_1},\ldots, \partial_{v_m}\}$. Now, by \cite[Lemma 7.2.7]{ABTW}, the center $\cA_{J}$ admits generators which are $\cG$-homogeneous, that is, they only depend on the variables $(w,z)$. This implies that $r\leq 1$ and, without loss of generality, we may suppose that the coordinates $(y,z)$ are all $\cG$-homogeneous, that is, $\partial_{v_j}(y) =0$ and $\partial_{v_j}(z_i) =0$ for all $i$ and $j$. As a consequence, apart from dividing it by a unit in $\cO_{X,\pa}$, $\omega$ admits a presentation of the form:
\[
\omega =\sum_{i=1}^e A_i(y,z) \frac{dz_i}{z_i} + B(y,z) dy.
\]
By hypothesis, moreover, apart from re-ordering the $z$-coordinates and dividing $\omega$ by a non-zero constant, we may suppose that $A_1(y,z) = y +o(z,y^2)$.

We now proceed by making the formal change of coordinates given in \cite[Proposition 13(a)]{C}. Note that this change of coordinates has the form $\hat{y} = y - \varphi(y,z)$; in particular, if $r=0$, then such a change of coordinates does not change the presentation of $\cA_J$, and we conclude directly from \cite[Proposition 13(a)]{C}. 

Suppose, therefore, that  $r=1$. In this case, let us detail the construction of $\varphi(y,z)$ introduced in \cite[Proposition 13(a)]{C}\footnote{The correspondence between our notation and that used \cite[Proposition 13(a)]{C} is: $e=n-1$, $A_i = a_i$, $B = a_n$, $y= x_n$ and $(x_1,\ldots,x_{n-1})=z$.}. This change is given by a countable iterations of changes of coordinates $y_0=y$, $y_{\ell+1} = y_{\ell} - \gamma_{\ell} z^{\alpha_{\ell}}y_{\ell}^{\beta_\ell}$, for $\ell \in \mathbb{N}$, such that $|\alpha_{\ell}|+ |\beta_\ell| \to \infty$ as $\ell \to \infty$ and $\gamma_{\ell} \in \mathbb{C}$. These changes yield a sequence of presentations:
\[
\omega =\sum_{i=1}^e A_i^{(\ell)}(y_{\ell},z) \frac{dz_i}{z_i} + B^{(\ell)}(y_{\ell},z) dy_{\ell},
\]
where the monomial $z^{\alpha_{\ell}}y_{\ell}^{\beta_\ell}$ is the initial part\footnote{In respect to the lexicographic order: 
\[
I,\,I'\in \mathbb{N}^{e+1}: \quad  I \leq I ' \iff (|I|,i_1,\ldots,i_{e+1}) \leq (|I'|,|I|,i_1',\ldots,i_{e+1}').
\]
} 
of the support of the Taylor expansion of $A_1^{(\ell)}(y_{\ell},z)$.
 We claim, by induction, that
\[
\widehat{\cA}_{J} = \cO_{X,\pa}[x_it^{1/a_i},y_{\ell}t^{1/b}, z_kt^{1/c_k}]_{l,1,s}
\]
for all $\ell$. In fact, if $\beta_{\ell}>0$, the result is clear since $y_{\ell+1} = y_{\ell} \times \text{Unit}$. So, assume that $\beta_{\ell} =0$. Now, as $z^{\alpha_{\ell}}$ is a monomial in the support of $A_1^{(\ell)}(y_{\ell},z)$, it is enough to show that $A_1^{(\ell)}(y_{\ell},z) t^{1/b} \in \cA_{J}$. To this end, note that:
\[
\nabla = A_1^{(\ell)}(y_{\ell},z) \partial_{y_{\ell}} - B^{(\ell)}(y_{\ell},z) z_1\partial_{z_1} \in \cF
\]
and, as $\cO_{X,\pa}[x_it^{1/a_i},y_{\ell}t^{1/b}, z_kt^{1/c_k}]_{l,1,s}$ is a $\cF$-invariant by the induction hypothesis:
\(
\nabla(y_{\ell}t^{1/b}) = A_1^{(\ell)}(y_{\ell},z)t^{1/b} \in \cA_J,
\)
as needed.

Now, taking the limit of the coordinates $y_{\ell}$ gives us a formal coordinate $\hat{y}$ and a presentation the desired presentation of the center:
\[
\widehat{\cA}_{J} = \cO_{X,\pa}[x_it^{1/a_i},\hat{y}t^{1/b}, z_kt^{1/c_k}]_{l,1,s}.
\]

\smallskip
\noindent
\emph{Case II:} Suppose that $l>0$. By definition, $x_1$ is a $\cF$-maximal contact element and $\partial_{x_1} \in \cF$. In particular, $\omega(\partial_{x_1}) \equiv 0$. Moreover, by \cite[Theorem 3.2.1]{ABTW}, the foliation $\cF$ splits along $H= V(x_1)$. This implies that, without loss of generality, $\omega$ is independent of the variable $x_1$, that is, it is the pull-back of a form $\omega_{|H_1}$ over $H_1$ by the locally defined projection $X \to H_1$. Let $\cG := \cF_{|H_1}$ and $\cA_K:= \cA_{J|H_1}$; by the previous observation, $\cG$ is pre-simple of type $(II)$ and $\cA_K$ is a $\cG$-aligned center with $l'=l-1<l$. We conclude by applying induction and lifting the coordinates (and, therefore, the normal forms) via the lifting $\ell_{x_1,\partial_{x_1}}$, see \cite[Definition 3.1.4]{ABTW}.
\end{proof}

\subsubsection{Formal characterization of pre-simple foliations of type (II)}\label{ssec:FormalCharacterizationPresimple}

Before turning to the prove that pre-simple foliations forms a dominant-thick class, it will be useful to develop formal methods to prove the converse of Remark \ref{RK:BasicPreSimpleII}(1). Our goal is to prove:

\begin{lemma}\label{lem:FormalCriteriaPresimpleII}
Let $(X,\cF,E)$ be a foliated logarithmic variety where $\cF$ is a co-rank one foliation. Fix a point $\pa \in X$, and suppose that:
\begin{enumerate}
\item There exists a non-divisorial $\cF$-invariant coordinate $\hat{y} \in \widehat{\cO}_{X,\pa}$, that is, $\cF(\hat{y}) \subset (\hat{y})$ and $H:=(\hat{y}=0)$ is a divisor such that $=E\cup H \neq E$ is SNC.
\item The formal foliation $\cF \cdot \widehat{\cO}_{X,\pa}$ is log-smooth in respect to $E\cup H$, but not in respect to $E$. 
\end{enumerate}
Then $(X,\cF,E)$ is pre-simple at $\pa$ of type (II). 
\end{lemma}
\begin{proof}
Let $\omega$ be a generator of $\cF^{\perp}_{\pa} $. By combining \cite[Prop. 2]{D2015} and \cite[Lemma 5]{C}, the hypothesis that $\omega$ is pre-simple of type (II) implies that $\tau(\cF,\pa) = e+1$ (where we recall that $e$ is the number of irreducible components of $E$ at $\pa$). By Lemma \ref{lem:NFdimensionalType}, there exists Euclidean coordinates $(z,v,x)$ such that:
\[
\omega = \sum_{i=1}^e A_i(z,v) \frac{dz_i}{z_i} + D(z,v) dv
\]
where $E = \{z_1\cdots z_e =0\}$. Consider now the coordinate $\hat{y} = \varphi(z,v,x)$. Note that $\varphi$ may be assumed independent of $x$, that is $\varphi(z,v,x) = \varphi(z,v,0)$, since $\hat{y}$ is $\cF$-invariant, by \cite[Lemma 7.2.6]{ABTW} (applied to the Rees algebra $\widehat{\cO}_{X,\pa}[t\hat{y}]$ in respect to the foliation $\{\partial_{x_1},\ldots,\partial_{x_{n-\tau}}\}$). We may, . Note, moreover, that $\partial_v\varphi(0,0,0) \neq 0$ by hypothesis (2). This implies that we may consider the coordinates $(z,\hat{y},x)$, over which we have:
\[
\begin{aligned}
\omega &= \sum_{i=1}^r \widetilde{C_i}(z,\hat{y}) \frac{dz_i}{z_i} + \widetilde{B}(z,\hat{y})\hat{y} \frac{d\hat{y}}{\hat{y}} \\
& = y^s \left(
\sum_{i=1}^r C_i(z,\hat{y}) \frac{dz_i}{z_i} + B(z,\hat{y}) \frac{d\hat{y}}{\hat{y}} 
\right)
\end{aligned}
\]
where $s\geq 0$. By (1) $\hat y$ is $\cF$ invariant, equivalently $\hat y$ divides $d\hat y \wedge \omega$, and so it follows that $s\geq 1$. Moreover, we claim that $s\leq 1$. In fact, suppose by contradiction that $s \geq 2$; in this case $(\hat{y}=0)$ is contained in the zero locus of $\omega$. This implies that the logarithmic singular locus of $\omega$ must have codimension $1$, a contradiction with the fact that $\omega$ generates $\cF_{\pa}^{\perp}$. Finally, from hypothesis $(2)$ and Lemma \ref{lem:PreSimpleLogSmooth}, we conclude that $(C_1,\ldots,C_r,B) = \widehat{\cO}_{X,\pa}$. We now conclude from Lemma \ref{lem:NFPresimpleII}.(2).
\end{proof}

\subsubsection{Orbifold pre-simple singularities form a dominant-thick class}\label{ssec:PreSimpleThick}

\begin{theorem}\label{thm:PreSimpleThick}
Let $\cC$ be the class of logarithmic manifolds $(X,\cF,E)$ where $X$ is complex analytic, and $\cF$ is a co-rank $1$ pre-simple foliation. Then $\cC^{{\rm orb}}$ is dominant-thick.
\end{theorem}
\begin{proof}
Note that the definition of pre-simple singularities is local, it is enough to verify the Proposition over germs. 

Fix a point $\pa \in X$. If $(X,\cF,E)$ is pre-simple of type (I) over $\pa$, then it is log-smooth at $\pa$ by Lemma \ref{lem:PreSimpleLogSmooth}. Now, log-smooth foliations form a thick class by \cite{ABTW} and, in particular, they are equally dominant-thick. It follows that all axioms of Definition \ref{def:AlmostThick} are verified locally at $\pa$. 

Next, assume that $(X,\cF,E)$ is pre-simple of type (II) over $\pa$. The first axiom (1) of Definition \ref{def:AlmostThick} is immediate from the normal form characterization from Lemma \ref{lem:NFPresimpleII}. Next, property (3) is immediate from Proposition \ref{prop:NormalFormAlligned}: in fact, the hypothesis implies that the $\cF$-aligned centre is of the form $\cO_{X}[x_it^{1/a_i}]_{l,0,0}$ while the formal presentation is independent of the $x$-variable; the restriction is therefore pre-simple by Lemma \ref{lem:NFPresimpleII}.

We finally turn to the proof of (2). Denote by $\cA_J$ the centre of blowing-up and consider the presentation given by Proposition \ref{prop:NormalFormAlligned}. Denote by $H$ the formal divisor given by $(y=0)$, and by $F$ the union of $E$ with $H$. Consider the formal foliation $\widehat{\cF}_{\pa} = \cF \cdot \widehat{\cO}_{X,\pa}$.  Direct inspection shows that $(X, \mathcal F, F)$ is pre-simple of type (I) and so by Lemma \ref{lem:PreSimpleLogSmooth},
it is log-smooth in respect to the formal divisor $F$. Note, moreover, that the centre $\cA_J \cdot \widehat{\cO}_{X,\pa}$ is compatible with the divisor $F$, and $\widehat{\cF}_{\pa}$-aligned. 

Denote by $\pi: (X', \cF',E') \to (X,\cF,E)$ the blow-up and consider a point $\pb \in \pi^{-1}(\pa)$. Denote by $F'$ the formal divisor defined at $\pb$ given by the union of $E$ with the strict transform of the formal divisor $H$. Note that, by (the same proof as the one given in) \cite[Theorem 7.1.3]{ABTW}, we know that $\cF' \cdot \widehat{\cO}_{X',\pb}$ is log-smooth in respect to $F'$. If  $\cF' \cdot \widehat{\cO}_{X',\pb}$ is log-smooth in respect to $E'$ (for instance, if $\pb$ is a point which does not intersect the strict transform of $H$), we conclude that $\cF'$ is pre-simple at $\pb$ by Lemma \ref{lem:PreSimpleLogSmooth}. Otherwise, we conclude from Lemma \ref{lem:FormalCriteriaPresimpleII}.
\end{proof}

\subsection{Orbifold simple singularities}

\subsubsection{Definition of simple foliations}\label{ssec:ReductionToSimple} 

The definition of \emph{simple} singularities is given in terms of precise normal forms. 
To this end, we start by recalling the following normal form result about pre-simple singularities:

\begin{theorem}[{\cite[Proposition 46]{C}}]
\label{thm:cano normal forms}
Let $(X,\cF,E)$ be a foliated logarithmic variety and suppose that $\cF$ is co-rank $1$ and pre-simple at a point $\pa \in X$. Let $\tau$ be the dimensional type of $\cF$; then $e\leq \tau \leq e+1$, where $e$ denotes the number of irreducible components of $E$ passing by $\pa$.

Moreover, there are formal coordinates $x= (x_1,\ldots,x_n) \in \widehat{\cO}_{X,\pa}$ adapted to $D$, where $D \subset (x_1\cdots x_{\tau} =0)$, such that $\cF$ is given locally at $\pa$ by a formal equation $\omega =0$ of one of the following types:

\begin{itemize}
\item[(A)] There are $\lambda_i \in \mathbb{C}^{\ast}$ such that:
\[
\omega = \sum_{i=1}^{\tau} \lambda_i \frac{dx_i}{x_i}
\]
We denote by $\beta$ the vector $(\lambda_1, \dots, \lambda_\tau)$
(note that $\lambda_i \neq 0$ for all $i$).

\item[(B)] There are integers $k$, with $1\leq k\leq \tau$, and $p_1,\ldots, p_k \in \mathbb{Z}_{\geq 0}$, a one variable formal series $\psi$ such that $\psi(0)=0$, and complex numbers $\alpha_2,\ldots,\alpha_{\tau}$ with $\alpha_i \neq 0$ for $i= k+1, \ldots, \tau$, and not all zero if $k=\tau$, and $\alpha_i =0 $ whenever $p_i=0$, such that:
\[
\omega = \sum_{i=1}^{k} p_i \frac{dx_i}{x_i} + \psi(x_1^{p_1} \cdots x_k^{p_k}) \sum_{i=2}^{\tau}  \alpha_i \frac{dx_i}{x_i}
\]
We denote by $\beta$ the vector $(\alpha_{k+1},\ldots,\alpha_{\tau})$.

\item[(C)] There are integers $k$, with $2\leq k\leq \tau$, $p_2,\ldots,p_k \in \mathbb{Z}_{\geq 0}$, and complex numbers $\alpha_2,\ldots,\alpha_{\tau}$ with $\alpha_i \neq 0$ for $i= k+1, \ldots, \tau$, and not all zero if $k=\tau$, and $\alpha_i =0 $ whenever $p_i=0$, such that:
\[
\omega = dx_1 - x_1 \sum_{i=2}^{k} p_i \frac{dx_i}{x_i} + x_2^{p_2} \cdots x_k^{p_k} \sum_{i=2}^{\tau}  \alpha_i \frac{dx_i}{x_i}
\]
\end{itemize}
\end{theorem}

\begin{definition}
Given a vector $\beta \in \mathbb{C}^m$, we say that it is non-resonant if :
\[
\gamma \in \mathbb{Z}_{\geq 0}^{m}, \quad \left(\left< \beta, \gamma \right> = 0 \quad \iff  \quad \gamma=0\right).
\]
\end{definition}

\begin{definition}[{\cite[Definition 8]{D2015}}]
\label{def:simple}
A point $\pa \in X$ is said to be a \emph{simple} point of $(X,\mathcal{F},E)$ if it has normal form of type (A) or (B), and the vector $\beta$ is non-resonant.
\end{definition}

\begin{example}
For a typical example of (C), let $p \in \mathbb{Z}_{\geq 1}$ and consider the foliation given by:
\[
  \omega =  dv - pv\frac{dz}{z}  - z^{p} \frac{dz}{z} \quad \text{ or } \quad \partial = (pv + z^{p}) \partial_v + z\partial_z ,
\]
over $\mathbb{C}^2$ and $E=(z=0)$. Note that it is log-smooth and satisfies the normal for (C), with $v=x_1$. The linearization of the vector-field has two distinct eigenvalues; but it hides a singularity with exponential transcendence behaviour, that is, a saddle-node. To see this, blow-up with center $\cO_{\mathbb{C}^2}[vt,z t^{1/p}]$ and consider the $v$-chart.
\end{example}

We recall the definition of non-dicritical co-rank one foliation singularities.
Let $(X, \mathcal F, E)$ be a foliated logarithmic manifold and let $\mathcal F^{{\rm sat}}$ be the corresponding foliation.  We say that $\mathcal F$ is {\bf non-dicritical} if for any 
bimeromorphic (or birational) morphism $\pi: (X',\cF',E') \to (X,\cF,E)$ centred over $\Sing \mathcal F^{{\rm sat}}$ and any irreducible divisor $F \subset \Exc \pi$, $F$ is invariant under the pull-back of $\cF^{{\rm sat}}$.

We will use the following characterisation of simple singularities.

\begin{lemma}
\label{lem:simple with enough seps}
Let $(X,\cF,E)$ be a foliated logarithmic variety and suppose that $\cF$ is co-rank $1$ and pre-simple at a point $\pa \in X$. Let $\tau$ be the dimensional type of $\cF$. 
\begin{enumerate}
\item It's normal form is of type (A) of (B) if, and only if, there exists a formal SNC divisor, with $\tau$ irreducible components, which is invariant by $\cF$.
\item Suppose the normal form is of type (A) or (B). Then it is simple if, and only if, it is non dicritical.
\end{enumerate}
\end{lemma}
\begin{proof}
We start by proving (1). In order to prove the direct implication, it is enough to consider the formal divisor $H = \{x_1 \cdots x_{\tau}=0\}$. We prove the converse via its contrapositive. More precisely, consider the normal form of type (C). It is enough to show that every hypersurface $H= \{h=0\}$ where $h(\pa) =0$ and $\partial_{x_1} h(\pa) \neq 0$ is not invariant by $\cF$. In fact, suppose by contradiction that there exists such a $H$ which is invariant by $\cF$. By Weierstrass preparation, we may suppose without loss of generality that:
\[
h = x_1 + g(x_2,\ldots,x_{\tau})
\]
Now, let $\eta = x_2\cdots x_{\tau} \omega$ be the holomorphic $1$-form associated to $\cF$. Since $h=0$ is invariant by $\cF$, we have that $dh \wedge  \eta $  is divisible by $h$. In particular:
\[
 \frac{x_1\cdots x_{\tau}}{x_i} \left( - x_1 p_i + \alpha_i x_2^{p_2} \cdots x_k^{p_k} - x_i\partial_{x_i}f\right)  =  -\frac{p_i x_1\cdots x_{\tau}}{x_i} (x_1+f), \quad i=2,\ldots,\tau
\]
where we set $p_i = 0$ if $i>k$. This yields the system of differential equations:
\[
 \alpha_i x_2^{p_2} \cdots x_k^{p_k} =  - p_if + x_i\partial_{x_i}f, \quad i=2,\ldots,\tau.
\]
Now, there exists $i_0$ such that $\alpha_{i_0}\neq 0$. If $i_0>k$, then
\[
\alpha_{i_0} x_2^{p_2} \cdots x_k^{p_k} =   x_{i_0}\partial_{x_{i_0}}f
\]
does not have a solution, since the right hand side is divisible by $x_{i_0}$, but not the left hand side. Finally, if $i_0\leq k$, suppose by contradiction that there exists a solution $f$, and consider its Taylor expansion, so that the differential equation yields:
\[
\alpha_{i_0} x_2^{p_2} \cdots x_k^{p_k} =   \sum_{\gamma \in \mathbb{N}^{\tau}} \left(-p_{i_0} + \gamma_{i_0}\right) f_{\gamma} \cdot  x_1^{\gamma_1} \cdots x_{\tau}^{\gamma_{\tau}}.
\]
By specializing the equation to the monomial $x^p = x_2^{p_2} \cdots x_k^{p_k}$, we get that 
\(
\alpha_{i_0} = f_{p} \cdot  \left(-p_{i_0} + p_{i_0}\right)   =0,
\)
a contradiction.

\medskip
We now turn to the proof of point (2). The converse implication follows from its contrapositive which is proved, for instance, in \cite[Proposition 10]{D2015}. The prove of the implication now follows from, essentially, the argument given in \cite[Remark 2.13]{CS20} which we reproduce for the convenience of the reader. Suppose by contradiction that the foliation is both simple, and admits a dicritical component. Let $\nu_F$ be the divisorial valuation associated to this dicritical component. Without loss of generality, there exists a sequence of smooth blow-ups $\pi: (X',\cF',E') \to (X,\cF,E)$ over which $F \subset E'$ (we emphasize that we are taking the strict transform of $\cF$ with respect to $T_{X'}$, i.e., $T_{\cF} \subset T_{X'}$, and not with respect to $T_{X'}(-\log E')$). Since being dicritical is a generic property over the divisor, we conclude that $\cF'$ is dicritical along $F$ over $X'$, that is, $F$ is not invariant by $\cF'$. By \cite[Theorem 4]{Cano-Mattei}, we can assume that this is a sequence of permissible blow-ups (in the sense of \cite[Definition 1]{C}). The contradiction now follows from (the proof of) \cite[Lemma 2.9]{CS20}.
\end{proof}

\subsubsection{Orbifold simple singularities form a dominant-thick class}\label{ssec:SimpleThick}

\begin{theorem}\label{thm:SimpleThick}
Let $\cC$ be the class of logarithmic manifolds $(X,\cF,E)$ where $X$ is complex analytic, and $\cF$ is a co-rank $1$ simple foliation. Then $\cC^{{\rm orb}}$ is dominant-thick.
\end{theorem}
\begin{proof}
Once again, it is enough to verify the Proposition over germs $(\pa \in X, \mathcal F, E)$. By Theorem \ref{thm:PreSimpleThick} we know that each of the three operations in Definition \ref{def:AlmostThick}  (i.e., taking products, weighted blow ups and restrictions to transverse centres) preserve pre-simple singularities.  It is also easy to verify that all three of these conditions preserve non-dicriticality of a foliation.

Thus, by Lemma \ref{lem:simple with enough seps} to conclude it suffices to show that taking products, weighted blow ups and restrictions to transverse centres preserve the property of having exactly $\tau$ (formal) separatrices at a point where $\tau$ is the type dimension of the singularity.

Let us first observe that the type dimension of a foliation does not change after taking the product of a foliation with a manifold (resp. restriction to a transverse centre).  Moreover, the product (resp. restriction) of each separatrix of $\mathcal F$ at $\pa$ gives a separatrix of the product (resp. restricted) foliation.  Thus, it follows that taking products and restrictions preserve
the property of the number of (formal) separatrices at a point being exactly the type dimension of the singularity.

It remains to show that this property is preserved by weighted blow ups $\pi\colon X' \to X$, equivalently, a blow up does not produce any singularities of type (C).  Let $\pb \in \pi^{-1}(\pa)$ be any point.   
Using notation as in Theorem \ref{thm:cano normal forms} let $S_{i} = \{x_i = 0\}$ and so $S:= S_1+ \dots+ S_\tau$ is the sum of all (formal) separatrices at $\pa$.  Since our blow up is adapted to $\mathcal F$ and the logarithmic foliation $(\mathcal F, S)$ is log smooth, we see
that our blow up is adapted to $(X, S)$ as well.  That is, we can complete $x_1, \dots, x_\tau$ to a coordinate system $x_1, \dots, x_\tau, y_1, \dots, y_{n-\tau}$ so that the centre of our blow up is
$\{x_{i_1} = \dots = x_{i_k} = y_{j_1} = \dots = y_{j_l} = 0\}$ (with appropriate weights).
Let $S' = \pi^{-1}(S)$ considered as a (formal) reduced divisor.
We observe 
via a direct calculation using the normal forms of simple singularities of type (A) and (B) and our adapted coordinates that 
$\Sing \mathcal F'$ is precisely the strata of the snc pair $(X', S')$.

In particular, near $\pb$ every codimension two component of $\Sing \mathcal F'$ is the intersection of two (formal) separatrices at $\pb$.  Examining the normal form of a type (C) pre-simple singularity we see that there is (at least) one component of the singular locus which is not the intersection of two 
separatrices at $\pb$, for instance, using notation as in Theorem \ref{thm:cano normal forms}, the component of the singular locus given by 
$\{x_1 = x_2 = 0\}$.  Therefore, the normal form of the singularity at $\pb$ is either type (A) or (B). 
\end{proof}

\section{Semi-simple Lie algebras: Irreducible representations of $\mathfrak{s}\mathfrak{l}_2$}\label{ssec:ExSemi-SimpleSl2}

Let us consider a rank $3$ complex foliation $\mathcal{F} = \mbox{Span}\{\partial_h,\partial_e,\partial_f\}$, which is an irreducible representation of $\mathfrak{s}\mathfrak{l}_2$, say $V_m = \mathbb{C}^{m+1}$. Note that $m\geq 1$, by hypothesis, since otherwise $\mbox{dim}V^m\leq 2$ and $\cF$ has rank $< 3$. 

\medskip
\noindent 
\emph{If $m=2$:} In this case, $\mathcal{F}$ is not saturated. Indeed, consider the standard basis $(x_0,x_1,x_2)$ of $\mathbb{C}^3$, so that:
\[
\partial_h = 2x_0 \partial_{x_0} - x_2\partial_{x_2} \qquad
\partial_e =  x_0\partial_{x_1} + 2x_1\partial_{x_2} \qquad
\partial_f = 2x_1 \partial_{x_0} + x_2\partial_{x_1}.
\]
Note that the saturation of $\mathcal{F}$ is equal to $\cD_{\mathbb{C}^3}$.

\medskip
\noindent 
\emph{If $m\geq 3$:} In this case, consider the standard basis standard basis $(x_0,\ldots,x_m)$ of $V_m$, so that $\mathcal{F}$ admits a presentation:
\[
\begin{aligned}
\partial_h = \sum_{i=0}^{m}(m - 2i)x_i\partial_{x_i}, \quad 
\partial_e = \sum_{i=1}^{m} i x_{i-1}\partial_{x_i}, \quad 
\partial_f = \sum_{i=0}^{m-1} (m-i) x_{i+1}\partial_{x_i}.
\end{aligned}
\]
Note that $\mathcal{F}$ is locally free. We know that it is not log canonical, thanks to Theorem \ref{th:CharacterizationSingular}, since $j^1_0(\partial_e)$ and $j^1_0(\partial_f)$ are nilpotent. 

In what follows, we show this result directly by a different argument:

\begin{lemma}\label{lem:sl2_not_LC}
Suppose that $m\geq 3$. Then $\cF$ is locally free, but it is not log canonical.
\end{lemma}
\begin{proof}
Let us first prove that the foliation is not log canonical at any point of the $x_0$-axis distinct from the origin. Fix $\xi \neq 0$ and perform the translation $x_0 = y_0 - \xi$. In these coordinates, we obtain:
\[
\left\{\begin{aligned}
\partial_h &= m(y_0-\xi)\partial_{y_0} + \sum_{i=1}^{m}(m - 2i)x_i\partial_{x_i}\\
\partial_e &=  (y_0-\xi)\partial_{x_1}+ \sum_{i=2}^{m} i x_{i-1}\partial_{x_i}\\
\partial_f &= x_1\partial_{y_0} + \sum_{i=1}^{m-1} (m-i) x_{i+1}\partial_{x_i}.
\end{aligned}\right.
\]
We now introduce the change of coordinates:
\[
y_i = x_i(y_0-\xi)^{-1+2i/m}, \qquad i=1,\ldots, m
\]
which yields:
\[
\left\{\begin{aligned}
\partial_h &= m(y_0-\xi)\partial_{y_0}\\
\partial_e &=  (y_0-\xi)^{2/m}\left(\partial_{y_1}+ \sum_{i=2}^{m} i y_{i-1}\partial_{y_i}\right)\\
\partial_f &= (y_0-\xi)^{-2/m} \left( y_1(y_0-\xi)\partial_{y_0} + \sum_{i=1}^{m-1} (m-i) y_{i+1}\partial_{y_i}\right) + o(2).
\end{aligned}\right.
\]
We rescale the generators by setting $X_h := \frac{1}{m(y_0-\xi)}\partial_h $, $X_e = \frac{1}{(y_0-\xi)^{1/m}}\partial_e$, and replacing $\partial_f$ by $X_f = (y_0-\xi)^{1/m}\partial_f - y_1(y_0-\xi)X_h $, we obtain:
\[
\begin{aligned}
X_h = \partial_{y_0}, \quad X_e = \partial_{y_1} + \sum_{i=2}^{m} i y_{i-1}\partial_{y_i}, \quad 
X_f = (m-1)y_2\partial_{y_1} + \sum_{i=2}^{m-1} (m-i) y_{i+1}\partial_{y_i} + o(2)
\end{aligned}
\]
Next, let us consider the change:
\[
z_i =  \sum_{j=1}^{k} (-1)^{k-j} S(k,j)y_1^{k-j}y_j = y_k +o(2) \qquad i=2,\ldots,m
\]
where $S(k,j)$ is the Stirling numbers of the second kind. This yields:
\[
\begin{aligned}
X_h = \partial_{y_0}, \quad X_e = \partial_{y_1} \quad 
X_f = (m-1)z_2\partial_{y_1} + \sum_{k=2}^m (m-k)z_{k+1} \partial_{z_k} + o(2)
\end{aligned}
\]
where the expression for $X_f$ follows from the fact that the degree of $X_f$ is zero, and $z_i = y_i + o(2)$, so the linear expression does not change. We conclude that the foliation is generated by:
\[
Y_h = \partial_{y_0}, \qquad Y_e = \partial_{y_1} \qquad Y_f = \sum_{k=2}^m (m-k)z_{k+1} \partial_{z_k} + o(2)
\]
since the linear part of $Y_f$ is nilpotent, we conclude that the foliation is not log canonical, and that there exists a non log canonical center along the axis $\partial_{y_0}$. There exists, therefore, a sequence of blow-ups over the $y_0$-axis minus the origin, that extracts negative log-discrepancy.

Finally, apart from first performing a sequence of preliminary blow-ups over the origin, we obtain a smooth model on which this sequence of blow-ups extends to the full $y_0$-axis. The non log-canonicity then follows at the origin.
\end{proof}

\begin{remark}
    This proof generalizes, in an simple way, to non-irreducible representation of $\mathfrak{s}\mathfrak{l}_2$.
\end{remark}

Finally, we finish our investigation with a last claim:

\begin{lemma}\label{lem:sl2_not_weightedLC}
Suppose that $m\geq 3$. The only $\cF$-aligned blow-up, whose center contains the origin, is the usual blow-up of the origin itself. In this case, the log-discrepancy is $0$.
\end{lemma}
\begin{proof}
Let $\cA_J$ be an $\cF$-aligned center whose support contains the origin; since the foliation is singular at the origin, $\cA_J$ must be $\cF$-invariant. 

Next, let by hypothesis, $\cA_J \cdot \cO_{\mathbb{C}^{m+1},0}=:\cA_{J,0}$ admits a presentation:
\[
\cA_{J,0} = \cO_{\mathbb{C}^4,0}[h_0t^{1/a_0}, \ldots, h_s t^{1/a_s}]^{int}
\]
where $s\leq m$, $a_0\leq \ldots \leq a_s \in \mathbb{N}$ and $(h_0,\ldots,h_s)$ can be completed into a system $(h_0,\ldots,h_m)$ of local coordinates of $\cO_{\mathbb{C}^{m+1},0}$. Now, consider the ideal $R_{1/a_0} \subset \mathfrak{m}_{\mathbb{C}^{m+1},0}$ and the canonical mapping:
\[
R_{1/a_0} \to \mathfrak{m}_{\mathbb{C}^{m+1},0}/\mathfrak{m}_{\mathbb{C}^{m+1},0}^2 =: V,
\]
and denote by $W$ it's image; since $h_0 \in R_{1/a_0}$, we know that $W\neq \emptyset$. Now, the derivations of $\cF$ define automorphisms on $V$ and, since $\cA_J$ is $\cF$-invariant, $W$ must be invariant by these automorphisms. This implies that $W = V$; in particular $s=m$, $a_0 =\ldots = a_m$ and $\cA_J$ is  the blow-up of the origin. One can now easily check by direct computation that the blow-up of the origin leads to $0$ log-discrepancy, as claimed.
\end{proof}

\appendix

\section{Proof of Theorem \ref{thm:ResSubsClasses}}\label{app:ResSubsClasses}

The proof follows the same exact construction from \cite[Section 8.3]{ABTW}; only one minor point needs to be modified in the third step of the proof.  We will show that the hypothesis that $\varphi$ is dominant allows us to conclude that a certain centre is transverse to an ambient foliation, not only aligned, allowing us to apply the weaker axiom from Definition \ref{def:AlmostThick}\eqref{defItem:AlmostthickRestriction}. In order to make clear this modification, we summarise most of the argument from \cite[Section 8.3]{ABTW}.

{\sc Step 1: Resolution of indeterminacies.} There are no changes; we may suppose that $\phi : X \to B$ is {a morphism} and $X$ {and $B$ are} smooth. We may also restrict our focus on the algebraic case.

{\sc Step 2: Embedding.}
The construction is the same, which we reproduce here for the convenience of the reader. Consider the product $Y = X \times B$ with projection $p_B:Y \to B$, the graph $Z = \Gamma(\varphi) \subset Y$ and the snc divisor $F = E \times B \subset Y$; denote by $\iota= id\times \varphi : X \to Y$ the graph embedding of $X$ with image $Z$, a closed analytic subset. Consider the {foliation $\cH$} given by the saturated pullback, i.e.,  \[T_{\cH}=\satpull{(p_B)}(T_{\cG})=(TX \times {T_{\cG}} )\cap T_{Y}(-\log F),\] where we recall that $(B,\cG,E)$ belongs to a dominant-thick class $\cC$.
Note that $(Y,\cH,F) \in \cC$ by Definition \ref{def:AlmostThick}\eqref{defItem:AlmostthickProduct}.
Since  $\varphi= p_B \circ \iota$, we have $\satpull{\phi}(\cF) = i^*(\cH_{{\boldsymbol | \boldsymbol |}Z})$.

{\sc Step 3: Foliated embedded resolution.} We proceed at first with the exact same argument, and we make a small addition in the end. In fact, we consider the resolution process given by \cite[Theorem 1.2.2]{ABTW} applied to the embedding $Z \subset Y$. In other words, there exists a locally finite weighted resolution by aligned centers
\[
\sigma': (Y', {\cH}',F') \to (Y,{\cH},F)
\]
where $\cH'$ is the strict transforms of ${\cH}$. By Definition \ref{def:AlmostThick}\eqref{defItem:AlmostthickFaligned}, the triple $(Y', {\cH}',F') \in \cC$. Moreover the strict transform $Z'\subset Y'$ of $Z$ is smooth, has normal crossings with the divisor $F'$, and forms an aligned centre for $\cH'$. As $Z'$ has normal crossings with $F'$, it is not contained in $F'$.

At this stage, we add the only argument not present in \cite{ABTW}: since the mapping $\varphi$ is dominant, we conclude that $Z' $ is also $\cH'$-transverse (and not only $\cH'$-aligned) and that $Z'$ is not contained in the orbifold locus of $Y'$. 
It follows from this extra observation and Definition \ref{def:AlmostThick}\eqref{defItem:AlmostthickRestriction} that the restriction $(Z', {\cH}'_{{\boldsymbol | \boldsymbol |}Z'}, F'_{| Z'}) \in \cC$.

{\sc Step 4: Identifying the foliations.} We proceed as in \cite{ABTW}: Write $\pi':Z' \to X$ for the induced morphism. Since $Z\subset Y$ is unaffected at generic points
we conclude that $\cF':= \satpull{(\pi')}(\cF) = {\cH}'_{{\boldsymbol | \boldsymbol |}Z'}$. It follows that $(Z',\cF',F'_{| Z'})$ belongs to class $\cC$, as needed.

\bibliography{bib.bib}
\bibliographystyle{alpha}

\end{document}